\documentclass[10pt,letterpaper]{amsart}
\usepackage{amsmath,amssymb,amsthm,mathtools}
\usepackage{enumitem}
\newtheorem{theorem}{Theorem}[section]
\newtheorem{lemma}[theorem]{Lemma}
\newtheorem{corollary}[theorem]{Corollary}
\numberwithin{equation}{section}
\newcommand{\N}{\mathbb N}
\newcommand{\ellinf}{\ell^\infty}
\newcommand{\Fret}{\mathcal F_{\mathrm{ret}}}
\newcommand{\Rret}{\mathcal R_{\mathrm{ret}}}
\newcommand{\co}{\operatorname{co}}
\newcommand{\dist}{\operatorname{dist}}
\newcommand{\supp}{\operatorname{supp}}
\title{Approximation by Retractions under a Projection Condition}
\author{H\"ulya Duru}
\thanks{Corresponding author: H\"ulya Duru, hduru@istanbul.edu.tr.}
\address{Department of Mathematics, Faculty of Science, Istanbul University, 34134 Istanbul, T\"urkiye}
\email{hduru@istanbul.edu.tr}
\author{Arkady Kitover}
\address{Department of Mathematics, Community College of Philadelphia, 1700 Spring Garden St., Philadelphia, PA 19130, USA}
\email{akitover@ccp.edu}
\author{Mehmet Orhon}
\address{Department of Mathematics and Statistics, University of New Hampshire, Durham, NH 03824, USA}
\email{mehmetzorhon@gmail.com}
\date{}

\begin{document}
\begin{abstract}
Let $h:\mathbb N\to\mathbb N$ be a map with $h(i)\to\infty$ and let $C_h:c_0\to c_0$ be the corresponding composition operator. We determine the operator norm and weighted norm distances from $C_h^{**}$ to the projections in the norm-closed convex hull of the second adjoints of composition operators induced by proper retractions. In the operator norm this distance equals $2(1-1/D_h)$, where $D_h$ is the supremum of the cardinalities of the classes of the equivalence relation generated by $j\sim h(j)$ on $h(\{i:h(i)\ne i\})$ and $1/\infty=0$; if $D_h<\infty$, it is also the least number of terms of a convex combination giving a distance less than $2$. Distances to projections given by finite convex combinations and the existence of projections giving these distances are also studied. For convex combinations with $m$ equal coefficients, the weighted distance is at most $1+1/m$ times the distance to the projections in the closed convex hull. Equality holds for every $m\ge1$ in one example. We also determine the weighted distance for $(Ax)_i=(1-p_i)x_i+p_ix_{h(i)}$, where $h$ is bijective and $0\le p_i\le1$, and characterize the existence of a projection giving the distance. The difference between the weighted distances to projections with $m$ equal coefficients and to all projections in the closed convex hull is at most $2\sup_i w_i/m$, where $w$ is a bounded strictly positive sequence. The constant $2$ cannot be decreased.
\end{abstract}

\maketitle

\section{Introduction}\label{sec:introduction}
Let $c_0$ denote the Banach space of real null sequences with the supremum norm. All scalars are real. A positive operator $T:c_0\to c_0$ is pre-Markov if and only if $T^{**}\mathbf1=\mathbf1$, where $\mathbf1=(1,1,\ldots)\in c_0^{**}=\ell^\infty$ \cite{DuruIlter2020}. These are exactly the operators given by $(Tx)_i=\sum_j p_{ij}x_j$ for matrices $(p_{ij})$ with $p_{ij}\ge0$, $\sum_jp_{ij}=1$ for every $i$ and $\lim_{i\to\infty}p_{ij}=0$ for every $j$. On a finite nonempty set $E$, every nonnegative matrix $(p_{ij})_{i,j\in E}$ with $\sum_{j\in E}p_{ij}=1$ for $i\in E$ is a convex combination of the matrices of $(C_hx)_i=x_{h(i)}$, $h:E\to E$. Under the additional condition $\sum_i p_{ij}=1$ for every $j$, permutation matrices suffice \cite{Birkhoff1946}. We study norm approximation by convex combinations of composition operators induced by retractions, with the further requirement that the approximating operator is a projection.

With pointwise multiplication, $c_0$ is a nonunital Banach algebra. For a Banach space $X$, $\mathcal L(X)$ denotes the Banach algebra of bounded linear operators on $X$ with the operator norm. For $\varnothing\ne\mathcal A\subseteq\mathcal L(X)$, $\co(\mathcal A)$ denotes its convex hull and $\dist(T,\mathcal A)=\inf_{Q\in\mathcal A}\|T-Q\|$ for $T\in\mathcal L(X)$.

A map $h:\N\to\N$, where $\N=\{1,2,\ldots\}$, is \emph{proper} if and only if $h(i)\to\infty$, or equivalently, $\operatorname{card}(h^{-1}(\{j\}))<\infty$ for every $j\in\N$. For proper $h$, the composition operator $C_h:c_0\to c_0$ is given by $(C_hx)_i=x_{h(i)}$. A map $g:\N\to\N$ is a \emph{retraction} if $g^2=g$. For every proper retraction $g$, $C_g$ is a pre-Markov projection and an algebra homomorphism. Let
\[
 \Rret=\{C_g^{**}:g\text{ is a proper retraction}\},\quad \Fret=\overline{\co(\Rret)}^{\|\cdot\|},
\]
where the closure is taken in $\mathcal L(\ell^\infty)$. Let $\mathcal P_{\mathrm{ret}}=\{Q\in\Fret:Q^2=Q\}$. The identity map $\mathrm{id}(i)=i$ is a proper retraction and $C_{\mathrm{id}}^{**}=I_{\ell^\infty}$. A convex combination of elements of $\Rret$ is not necessarily a projection. For $T\in\mathcal L(\ell^\infty)$, $\dist(T,\Fret)\le\dist(T,\mathcal P_{\mathrm{ret}})$. For $h(i)=i+1$,
\[
 \dist(C_h^{**},\Fret)=1<2=\dist(C_h^{**},\mathcal P_{\mathrm{ret}}).
\]
For proper $h$, our problem is to determine the distance to $\mathcal P_{\mathrm{ret}}$ and the number of terms required in a convex combination. For the equivalence relation generated by $j\sim h(j)$ on $h(\{i:h(i)\ne i\})$, let $D_h$ be the supremum of the cardinalities of its classes, with $D_h=1$ if the set is empty. By Theorems~\ref{thm:ordinaryDistance} and~\ref{thm:ordinaryFiniteDistance}, $\dist(C_h^{**},\mathcal P_{\mathrm{ret}})=2(1-1/D_h)$, with $1/\infty=0$. For $D_h<\infty$, $D_h$ is the minimum number of terms required for the distance to be less than $2$.

For $m\in\N$, $\mathcal P_{\mathrm{ret},m}$ consists of the elements $Q\in\mathcal P_{\mathrm{ret}}$ of the form $Q=\sum_{\ell=1}^m\lambda_\ell C_{g_\ell}^{**}$, where $C_{g_\ell}^{**}\in\Rret$, $\lambda_\ell\ge0$ and $\sum_{\ell=1}^m\lambda_\ell=1$. The corresponding set with $\lambda_\ell=1/m$ for $1\le\ell\le m$ is denoted by $\mathcal P_m^{\rm eq}$. The maps $g_\ell$ need not be distinct. The weighted norm is defined in Section~\ref{sec:weighted}. For a bounded strictly positive sequence $w$, Theorem~\ref{thm:weightedDistance} determines the weighted distance $2s_0(h,w)$ to $\mathcal P_{\mathrm{ret}}$ by inequalities on classes of an equivalence relation. For $h^2\ne h$, Theorem~\ref{thm:weightedMinimumExistence} characterizes the existence of a projection giving this distance by the finiteness of the classes and a uniform convergence condition. The distance is unchanged if properness of the retractions is not required, but the existence conditions differ.

Theorem~\ref{thm:finiteCombinations} determines the distances to $\mathcal P_m^{\rm eq}$ and $\mathcal P_{\mathrm{ret},m}$ by integer inequalities and partitions of $\{1,\ldots,m\}$, respectively. By Theorem~\ref{thm:rateBound},
\[
 \dist_w(C_h^{**},\mathcal P_m^{\rm eq})\le(1+1/m)\dist_w(C_h^{**},\mathcal P_{\mathrm{ret}}).
\]
Equality holds for every $m\ge1$ in Theorem~\ref{thm:rateExample}. For $w\in c_0$, Section~\ref{sec:vanishing} reduces these distances to finitely many inequalities. All three distances are rational if $w_i\in\mathbb Q$ for every $i$. A projection giving the distance to $\mathcal P_{\mathrm{ret}}$ always exists and can be chosen in $\mathcal P_{\mathrm{ret},m}$ for some $m$. Theorem~\ref{thm:rationalCoefficients} gives a necessary and sufficient rationality condition for such a projection in $\mathcal P_m^{\rm eq}$.

Section~\ref{sec:positiveIsometries} concerns the pre-Markov operator $A:c_0\to c_0$ given by $(Ax)_i=(1-p_i)x_i+p_ix_{h(i)}$, where $h:\N\to\N$ is bijective and $0\le p_i\le1$. For constant $p_i=p$, Theorem~\ref{thm:operatorAOrdinary} gives the operator norm distances for every $0\le p\le1$. For arbitrary $p_i$, Theorem~\ref{thm:generalWeightedDistance} determines the weighted distances, and Theorem~\ref{thm:weightedDistanceForA} gives a finer description when $p_i\le1/2$ for every $i$. One example has $A^{**}\in\co(\Rret)$ and $\dist(A^{**},\mathcal P_{\mathrm{ret}})<\dist(A^{**},\mathcal P_{\mathrm{ret},m})$ for every $m\ge1$. By Theorem~\ref{thm:operatorAGeneralMinimum}, $\sup_i p_i<1$ guarantees the existence of a projection in $\mathcal P_{\mathrm{ret}}$ giving the distance. The condition $p_i<1$ for every $i$ is insufficient. Theorem~\ref{thm:generalWeightedDistance} gives
\[
 0\le\dist_w(A^{**},\mathcal P_m^{\rm eq})-\dist_w(A^{**},\mathcal P_{\mathrm{ret}})\le2\sup_i w_i/m.
\]
The constant $2$ cannot be decreased. In one example, the unique pre-Markov projection $P:c_0\to c_0$ with $\|A^{**}-P^{**}\|_w=\dist_w(A^{**},\mathcal P_{\mathrm{ret}})$ satisfies $\dist(P^{**},\Fret)=2$. In another, a projection giving the distance exists in $\mathcal P_{\mathrm{ret}}$, but not in $\bigcup_{m\ge1}\mathcal P_{\mathrm{ret},m}$.

The structure of Markov projections is studied in \cite{Blackwell1942,Doob1942,KemenySnell1960,Seneta1981} and that of positive contractive projections in \cite{Ando1966,Douglas1965,HuijsmansPagter1986,Triki1990}. Finite-dimensional results for nonnegative idempotent matrices are given in \cite{GonzalezHartfiel1991,GonzalezTorres2017}. Distances from orthogonal projections to an idempotent are studied in \cite{ZhangTianXu2026}. Approximation by Markov operators and properties of their convex combinations are studied in \cite{Brown1966,Foguel1968}. Here the approximants are projections in $\Fret$. The sets $F_\gamma$ in Lemma~\ref{lem:idempotent} are finite because the operators preserve $c_0$. This finiteness condition distinguishes the existence results on $c_0$ from those on $\ell^\infty$.

\section{Operator norm and convex combinations of retractions}\label{sec:ordinary}
Let $e_j$ and $\delta_j$ denote the $j$-th unit vectors in $c_0$ and $\ell^1$, respectively. The positive cone of $\ell^1$ is $\ell^1_+$ and $\supp p=\{j\in\N:p(j)\ne0\}$ for $p\in\ell^1$. For a pre-Markov operator $T:c_0\to c_0$, let $p_{ij}=(Te_j)_i$ and $p_i=(p_{ij})_{j\ge1}\in\ell^1_+$. Then $\|p_i\|_{\ell^1}=1$, $(Tx)_i=\langle p_i,x\rangle$ for $x\in c_0$ and $(T^{**}x)_i=\langle p_i,x\rangle$ for $x\in\ell^\infty$, where $\langle p,x\rangle=\sum_{j\ge1}p(j)x_j$. For $z\in\ell^1$, $z_j=z(j)$. For pre-Markov operators $T,S:c_0\to c_0$, with $p_i$ and $q_i$ defined as above,
\[
 \|T-S\|=\|T^{**}-S^{**}\|=\sup_{i\ge1}\|p_i-q_i\|_{\ell^1}.
\]
For $u,v\in\ell^1_+$ with $\|u\|_{\ell^1}=\|v\|_{\ell^1}=1$,
\[
 \|u-v\|_{\ell^1}=2(1-\sum_{j\in\N}\min\{u(j),v(j)\}).
\] In particular, $\|\delta_t-u\|_{\ell^1}=2(1-u(t))$ for $t\in\N$.

The following lemma gives the corresponding result in \cite{Blackwell1942,Doob1942} for pre-Markov projections on $c_0$.
\begin{lemma}\label{lem:idempotent}
Let $Q:c_0\to c_0$ be pre-Markov with $Q^2=Q$ and $q_i$ as above. There are pairwise disjoint nonempty finite sets $F_\gamma\subseteq\N$, $\gamma\in\Gamma$, and vectors $\pi_\gamma\in\ell^1_+$ with $\|\pi_\gamma\|_{\ell^1}=1$ and $\supp\pi_\gamma=F_\gamma$ such that $q_j=\pi_\gamma$ for $j\in F_\gamma$ and
\[
 q_i=\sum_{\gamma\in\Gamma}\left(\sum_{u\in F_\gamma}q_i(u)\right)\pi_\gamma\quad(i\in\N).
\]
\end{lemma}
\begin{proof}
We fix $i\in\N$ and write $\mu=q_i$. Since $Q^2=Q$, $\langle\mu,Q^{**}x\rangle=\langle\mu,x\rangle$ for $x\in\ell^\infty$. For $t\in\N$, $f_t=Qe_t$ satisfies $Qf_t=f_t$. Then
\[
 (Q(f_t^2))_j-f_t(j)^2=\sum_kq_j(k)(f_t(k)-f_t(j))^2\ge0.
\]
For $x=f_t^2$, $\sum_j\mu(j)((Q(f_t^2))_j-f_t(j)^2)=0$. Hence $\mu(j)q_j(k)>0$ implies $f_t(k)=f_t(j)$ for every $t\in\N$, and $q_k=q_j$. If $\mu(j)>0$, then $\mu(j)=\sum_\ell\mu(\ell)q_\ell(j)>0$. Thus $\mu(\ell)q_\ell(j)>0$ for some $\ell\in\N$, $q_j=q_\ell$ and $q_j(j)>0$.

Since $i$ is arbitrary, $q_i(j)>0$ implies $j\in\supp q_j$, and $q_i(j)q_j(k)>0$ implies $q_k=q_j$. We write $F_\gamma$, $\gamma\in\Gamma$, for the distinct sets $\supp q_j$ with $q_j(j)>0$. These sets are pairwise disjoint, and $\pi_\gamma=q_j$ for $j\in F_\gamma$. Since $q_i=\sum_jq_i(j)q_j$, $q_i=\sum_{\gamma\in\Gamma}(\sum_{j\in F_\gamma}q_i(j))\pi_\gamma$. For $t\in F_\gamma$, $(Qe_t)_j=\pi_\gamma(t)>0$ for every $j\in F_\gamma$. Since $Qe_t\in c_0$, $F_\gamma$ is finite.
\end{proof}

Let $V_h=\{i\in\N:h(i)\ne i\}$ and $R_h=h(V_h)$. Then $h(R_h)\subseteq R_h$. Let $\sim_h$ be the smallest equivalence relation on $R_h$ with $j\sim_h h(j)$ for $j\in R_h$, and let $\mathcal B_h=R_h/{\sim_h}$. $D_h=1$ if $R_h=\varnothing$ and $D_h=\sup_{B\in\mathcal B_h}\operatorname{card}(B)$ otherwise.
\begin{theorem}\label{thm:ordinaryDistance}
Let $h:\N\to\N$ be proper. Then
\begin{equation}
 \dist(C_h^{**},\mathcal P_{\mathrm{ret}})=\begin{cases}2(1-1/D_h),&D_h<\infty,\\2,&D_h=\infty.\end{cases}\label{eq:unweighted-projection-distance}
\end{equation}
For $D_h<\infty$, there exist proper retractions $g_1,\ldots,g_{D_h}$ with $Q=D_h^{-1}\sum_{j=1}^{D_h}C_{g_j}^{**}$. Then $Q^2=Q$ and $\|C_h^{**}-Q\|=2(1-1/D_h)$. For $D_h=\infty$, $\|C_h^{**}-I_{\ell^\infty}\|=2$.
\end{theorem}
\begin{proof}
The map $T\mapsto T^{**}$ from $\mathcal L(c_0)$ into $\mathcal L(\ell^\infty)$ is a linear isometry with closed range. If $T_n$ is pre-Markov and $\|T_n-T\|\to0$, then $T\ge0$ and $\|T^{**}\mathbf1-\mathbf1\|_\infty\le\|T-T_n\|\to0$. Thus every $Q\in\Fret$ has the form $T^{**}$ for a pre-Markov operator $T:c_0\to c_0$. For $Q\in\mathcal P_{\mathrm{ret}}$, we have $(T^2-T)^{**}=Q^2-Q=0$ and $T^2=T$.

For $Q\in\mathcal P_{\mathrm{ret}}$ with $d=\|C_h^{**}-Q\|<2$, we write $\varepsilon=1-d/2$ and take $q_i$ as in Lemma~\ref{lem:idempotent}. Then $q_i(h(i))\ge\varepsilon>0$ for every $i\in\N$. For $t\in R_h$, $t=h(i)$ for some $i\in V_h$. Since $q_i(t)>0$, Lemma~\ref{lem:idempotent} gives $t\in F_\gamma$ for some $\gamma\in\Gamma$. For $j\in R_h\cap F_\gamma$, $q_j(h(j))=\pi_\gamma(h(j))>0$. Hence $h(j)\in F_\gamma$. Thus every $B\in\mathcal B_h$ is contained in some $F_\gamma$. For such $B$, $\pi_B=\pi_\gamma$. For $t\in B$, there exists $i$ with $h(i)=t$. Then $\varepsilon\le q_i(t)\le\pi_B(t)$ and $\operatorname{card}(B)\varepsilon\le\sum_{t\in B}\pi_B(t)\le1$. Hence $d\ge2(1-1/\operatorname{card}(B))$ for every $B\in\mathcal B_h$, and $D_h<\infty$. For $R_h=\varnothing$, $D_h=1$ and the lower bound is $0$.

Suppose $D_h<\infty$. We write $D=D_h$ and let $B(t)$ be the equivalence class containing $t\in R_h$. For $B=\{b_1,\ldots,b_k\}\in\mathcal B_h$, let $r_B(s)=b_{1+((s-1)\bmod k)}$. For $1\le s\le D$, let
\begin{equation}
 g_s(i)=\begin{cases}r_B(s),&i\in B,\\r_{B(h(i))}(s),&i\in V_h\setminus R_h,\\i,&i\notin V_h\cup R_h.\end{cases}\label{eq:equal-coefficients-retraction-construction}
\end{equation}
For each $B\in\mathcal B_h$, the set $B\cup h^{-1}(B)$ is finite. The definition of $g_s$ gives $g_s^2=g_s$ and $\operatorname{card}(g_s^{-1}(\{j\}))<\infty$ for every $j\in\N$. Since $g_t\circ g_s=g_t$ for $1\le s,t\le D$, $C_{g_s}^{**}C_{g_t}^{**}=C_{g_t}^{**}$. Thus, for $Q=D^{-1}\sum_{s=1}^DC_{g_s}^{**}$, $Q^2=Q$ and $q_i(h(i))\ge1/D$ for every $i\in\N$. Hence $\|C_h^{**}-Q\|\le2(1-1/D)$. For $D_h=\infty$, $\|C_h^{**}-I_{\ell^\infty}\|=2$.
\end{proof}

For $h(i)=i+1$, $D_h=\infty$. By Theorem~\ref{thm:ordinaryDistance}, $\dist(C_h^{**},\mathcal P_{\mathrm{ret}})=2$. If $g^2=g$ and $g(i)=i+1$, then $g(i+1)=i+1$. Thus, for $R\in\Fret$, $(Re_{i+1})_i+(Re_{i+2})_{i+1}\le1$. Hence $\|C_h^{**}-R\|\ge1$. For $j\ge1$, let $g_o(2j-1)=g_o(2j)=2j$, $g_e(2j-1)=2j-1$ and $g_e(2j)=2j+1$. Both maps are proper retractions and $\|C_h^{**}-(C_{g_o}^{**}+C_{g_e}^{**})/2\|=1$.

\begin{theorem}\label{thm:ordinaryFiniteDistance}
Let $h:\N\to\N$ be proper and $m\in\N$. Then
\begin{equation}
 \dist(C_h^{**},\mathcal P_{\mathrm{ret},m})=\begin{cases}2(1-1/D_h),&D_h\le m,\\2,&D_h>m.\end{cases}\label{eq:ordinary-fixed-count-distance}
\end{equation}
For $D_h\le m$, the projection in Theorem~\ref{thm:ordinaryDistance} gives the distance. For $D_h>m$, the distance is given by $Q=I_{\ell^\infty}$.
\end{theorem}
\begin{proof}
For $Q\in\mathcal P_{\mathrm{ret},m}$, $\operatorname{card}(\supp q_i)\le m$ for every $i\in\N$. If $\|C_h^{**}-Q\|<2$, then, as in the proof of Theorem~\ref{thm:ordinaryDistance}, each $B\in\mathcal B_h$ is contained in some $F_\gamma$. For $j\in F_\gamma$, $\operatorname{card}(B)\le\operatorname{card}(F_\gamma)=\operatorname{card}(\supp q_j)\le m$. Hence $D_h\le m$.

For $D_h>m$, we obtain $2\le\|C_h^{**}-Q\|\le2$ for every $Q\in\mathcal P_{\mathrm{ret},m}$. For $D_h\le m$, the projection $Q$ in Theorem~\ref{thm:ordinaryDistance} belongs to $\mathcal P_{\mathrm{ret},m}$. Hence, by Theorem~\ref{thm:ordinaryDistance}, $\dist(C_h^{**},\mathcal P_{\mathrm{ret},m})=2(1-1/D_h)$.
\end{proof}

\section{Weighted distances and projections}\label{sec:weighted}

For $w=(w_i)\in\ell^\infty$ with $w_i>0$ for every $i\in\N$, let $W=\sup_i w_i$ and $M_w\in\mathcal L(\ell^\infty)$ be given by $(M_wx)_i=w_ix_i$. For $S,T\in\mathcal L(\ell^\infty)$ and $\varnothing\ne\mathcal A\subseteq\mathcal L(\ell^\infty)$, $\|S\|_w=\|M_wS\|$ and $\dist_w(T,\mathcal A)=\inf_{Q\in\mathcal A}\|T-Q\|_w$. Since $w_i>0$ for every $i$, $\|\cdot\|_w$ is a norm, but it need not be equivalent to the operator norm.
For $S\in\mathcal L(\ell^\infty)$ such that $((Se_j)_i)_{j\ge1}\in\ell^1$ and $(Sx)_i=\sum_{j\ge1}(Se_j)_ix_j$ for every $x\in\ell^\infty$ and $i\in\N$, $S_i=((Se_j)_i)_{j\ge1}$. In particular, $q_i=Q_i$ for $Q\in\Fret$. Then $\|S\|_w=\sup_i w_i\|S_i\|_{\ell^1}$.

For proper $h$ and $s>0$, let $A_s=\{i:w_i>s\}$, $T_s=h(A_s)$ and $a(t)=\max\{w_i:h(i)=t\}$ for $t\in h(\N)$. Since $h$ is proper, $a(t)$ is well defined. For $t\in T_s=\{v\in h(\N):a(v)>s\}$, $\alpha_s(t)=1-s/a(t)>0$. As in Section~\ref{sec:ordinary}, let $\sim_s$ be the smallest equivalence relation on $T_s$ with $j\sim_s h(j)$ for $j\in T_s\cap A_s$, and let $\mathcal B_s=T_s/{\sim_s}$. The condition is
\begin{equation}
 \sum_{t\in B}\alpha_s(t)\le1\qquad(B\in\mathcal B_s).
 \label{eq:class-sum-condition}
\end{equation}
$s_0(h,w)=\inf\{s>0:\text{\eqref{eq:class-sum-condition} holds}\}$. For $s\ge W$, $T_s=\varnothing$. For $r>s>0$, $T_r\subseteq T_s$, $\alpha_r(t)\le\alpha_s(t)$ for $t\in T_r$, and each $B\in\mathcal B_r$ is contained in some $B'\in\mathcal B_s$. Hence \eqref{eq:class-sum-condition} at $s$ implies \eqref{eq:class-sum-condition} at $r$.

\begin{theorem}\label{thm:weightedDistance}
Let $h:\N\to\N$ be proper and $w\in\ell^\infty$ with $w_i>0$ for every $i$. Then
\begin{equation}
 \dist_w(C_h^{**},\mathcal P_{\mathrm{ret}})=2s_0(h,w).
 \label{eq:weighted-projection-distance}
\end{equation}
For every $s>s_0(h,w)$, there exist $m\in\N$ and $Q_s\in\mathcal P_m^{\rm eq}$ such that $\|C_h^{**}-Q_s\|_w\le2s$. Also, $s_0(h,w)=0$ if and only if $h^2=h$.
\end{theorem}
\begin{proof}
For $Q\in\mathcal P_{\mathrm{ret}}$ with $\|C_h^{**}-Q\|_w\le2s$, $s>0$, $q_i(h(i))\ge1-s/w_i>0$ for $i\in A_s$. As in the proof of Theorem~\ref{thm:ordinaryDistance}, every $B\in\mathcal B_s$ is contained in some $F_\gamma$. $\pi_B=\pi_\gamma$. For $t\in B$, there exists $i$ with $h(i)=t$ and $w_i=a(t)$. Then $\alpha_s(t)\le q_i(t)\le\pi_B(t)$. Hence $\sum_{t\in B}\alpha_s(t)\le1$ and $s\ge s_0(h,w)$.

We choose $s_0<s'<r<s$. For $B\in\mathcal B_r$, $B\subseteq B'$ for some $B'\in\mathcal B_{s'}$. For every nonempty finite $F\subseteq B$,
\[
1\ge\sum_{v\in F}\alpha_{s'}(v)>\operatorname{card}(F)(1-s'/r).
\]
Hence $\operatorname{card}(B)<r/(r-s')=: \kappa$. By \eqref{eq:class-sum-condition}, there exists $\pi_B\in\ell^1_+$ with $\|\pi_B\|_{\ell^1}=1$, $\supp\pi_B=B$ and $\pi_B(v)\ge\alpha_r(v)$ for $v\in B$.

We write $I_B=\{i\in A_r\setminus T_r:h(i)\in B\}$ and define $Q_r$ by $(Q_rx)_i=\langle\pi_B,x\rangle$ for $i\in B\cup I_B$, and $(Q_rx)_i=x_i$ otherwise. Since the sets $B\cup I_B$ are pairwise disjoint and $B\cup h^{-1}(B)$ is finite, $Q_r(c_0)\subseteq c_0$, $Q_r^2=Q_r$ and $\|C_h^{**}-Q_r^{**}\|_w\le2r$.

For $M\in\N$ and $B=\{v_1,\ldots,v_d\}\in\mathcal B_r$, let $k_j=\lfloor M\pi_B(v_j)\rfloor$ for $j<d$ and $k_d=M-\sum_{j<d}k_j$, where $\lfloor x\rfloor$ denotes the largest integer less than or equal to $x$. For $\pi_{B,M}=\sum_{j=1}^d(k_j/M)\delta_{v_j}$, $\pi_{B,M}\in\ell^1_+$, $\|\pi_{B,M}\|_{\ell^1}=1$ and $\|\pi_{B,M}-\pi_B\|_{\ell^1}\le2(d-1)/M<2\kappa/M$.

We take $r_B:\{1,\ldots,M\}\to B$ with $\operatorname{card}(r_B^{-1}(\{v\}))=M\pi_{B,M}(v)$. For $g_\ell(i)=r_B(\ell)$ for $i\in B\cup I_B$ and $g_\ell(i)=i$ otherwise, each $g_\ell$ is a proper retraction, as in the proof of Theorem~\ref{thm:ordinaryDistance}. For $Q_{r,M}=M^{-1}\sum_{\ell=1}^M C_{g_\ell}^{**}$, $Q_{r,M}\in\mathcal P_M^{\rm eq}$ and $\|Q_{r,M}-Q_r^{**}\|\le2\kappa/M$. Hence
\[
\|C_h^{**}-Q_{r,M}\|_w\le2r+2W\kappa/M\le2s
\]
for $M\ge W\kappa/(s-r)$.

If $h^2=h$, then $C_h^{**}\in\mathcal P_{\mathrm{ret}}$ and $s_0=0$. Otherwise, there exists $i$ with $j=h(i)\ne h(j)$. For $0<s<w_iw_j/(w_i+w_j)$, $j\sim_s h(j)$ and $\alpha_s(j)+\alpha_s(h(j))\ge2-s/w_i-s/w_j>1$. Hence $s_0\ge w_iw_j/(w_i+w_j)>0$.
\end{proof}

For $w\notin c_0$, it is possible that $\{Q\in\mathcal P_{\mathrm{ret}}:\|C_h^{**}-Q\|_w=2s_0(h,w)\}=\varnothing$ (Theorem~\ref{thm:nonminimum-example}).

Suppose $h^2\ne h$ and $s_0=s_0(h,w)$. For $B\in\mathcal B_{s_0}$ and a nonempty finite set $F\subseteq B$, finitely many pairs $(j,h(j))$, with $j\in T_{s_0}\cap A_{s_0}$, suffice to place $F$ in one equivalence class. Since $a(v)>s_0$ for $v\in F$ and $w_j>s_0$, $a(j)>s_0$ for these pairs, $F$ is contained in some $B_r\in\mathcal B_r$ for $r>s_0$ sufficiently close to $s_0$. The inequality $\sum_{v\in F}(1-r/a(v))\le1$, first as $r\downarrow s_0$ and then with the supremum over finite $F\subseteq B$, gives \eqref{eq:class-sum-condition} at $s_0$.

With $\alpha(v)=\alpha_{s_0}(v)$, for $K\ge1$ let
\begin{equation}
\eta_K=\sup_{B\in\mathcal B_{s_0}}\inf_{\substack{F\subseteq B\\\operatorname{card}(F)\le K}}\sum_{v\in B\setminus F}\alpha(v),\label{eq:uniform-tail-quantity}
\end{equation}
with $\eta_K=0$ if $T_{s_0}=\varnothing$.

\begin{theorem}\label{thm:weightedMinimumExistence}
Let $h:\N\to\N$ be proper, $h^2\ne h$, and let $w\in\ellinf$ be strictly positive. Then
\[
 \exists Q\in\mathcal P_{\mathrm{ret}}:\ \|C_h^{**}-Q\|_w=2s_0
 \iff
 \begin{cases}
 \operatorname{card}(B)<\infty &(B\in\mathcal B_{s_0}),\\
 \displaystyle\lim_{K\to\infty}\eta_K=0.
 \end{cases}
\]
There is such a $Q$ with $q_i=\pi_B$ for $i\in B\in\mathcal B_{s_0}$, where $\pi_B$ is given by \eqref{eq:classUnitVector}.
\end{theorem}
\begin{proof}
If $T_{s_0}=\varnothing$, then $A_{s_0}=\varnothing$ and $s_0=W$. Both conditions hold for $Q=I_{\ell^\infty}$. By Theorem~\ref{thm:weightedDistance}, $2s_0\le\|C_h^{**}-Q\|_w\le2W=2s_0$.

Suppose $T_{s_0}\ne\varnothing$ and $Q\in\mathcal P_{\mathrm{ret}}$ satisfies $\|C_h^{**}-Q\|_w=2s_0$. As in the proof of Theorem~\ref{thm:weightedDistance}, every $B\in\mathcal B_{s_0}$ is contained in some $F_\gamma$. Thus $\operatorname{card}(B)<\infty$ and $\pi_B(v)\ge\alpha(v)$ for $v\in B$, where $\pi_B=\pi_\gamma$.
For $\varepsilon>0$, we choose $R=\sum_{\ell=1}^M\lambda_\ell C_{g_\ell}^{**}\in\co(\Rret)$ with $\|Q-R\|<\varepsilon$. For $i_B\in B$, let $F_B=B\cap\supp R_{i_B}$. Then $\operatorname{card}(F_B)\le M$ and
\[
 \sum_{v\in B\setminus F_B}\alpha(v)\le\|\pi_B-R_{i_B}\|_{\ell^1}<\varepsilon.
\]
Hence $\eta_M\le\varepsilon$. Since $\eta_{K+1}\le\eta_K$, $\lim_{K\to\infty}\eta_K=0$.

Conversely, suppose $\operatorname{card}(B)<\infty$ for every $B\in\mathcal B_{s_0}$ and $\eta_K\to0$. For $b_B\in B$, let
\begin{equation}
 \pi_B=\sum_{v\in B}\alpha(v)\delta_v+\left(1-\sum_{v\in B}\alpha(v)\right)\delta_{b_B}.\label{eq:classUnitVector}
\end{equation}
We take $I_B$ and $P=Q_{s_0}$ as in the proof of Theorem~\ref{thm:weightedDistance}, with $r=s_0$ and $\pi_B$ given by \eqref{eq:classUnitVector}. Then $P$ is pre-Markov, $P^2=P$ and $\|C_h^{**}-P^{**}\|_w\le2s_0$.

For $\varepsilon>0$, there exists $K$ with $\eta_K<\varepsilon/4$. For each $B\in\mathcal B_{s_0}$, there exists $F_B\subseteq B$ with $\operatorname{card}(F_B)\le K$ and $\sum_{v\in B\setminus F_B}\alpha(v)<\varepsilon/4$. For $E_B=F_B\cup\{b_B\}$, let $\nu_B=\sum_{v\in E_B}\pi_B(v)\delta_v+(\sum_{v\in B\setminus E_B}\pi_B(v))\delta_{b_B}$. Then $\operatorname{card}(\supp\nu_B)\le K+1$ and $\|\pi_B-\nu_B\|_{\ell^1}<\varepsilon/2$.

We choose $M>4(K+1)/\varepsilon$. As in the proof of Theorem~\ref{thm:weightedDistance}, with $\nu_B$ in place of $\pi_B$ and $\supp\nu_B$ in place of $B$ in the definition of the approximating vector, let $\nu_{B,M}$ be the approximating vector. Then
\[
 \sup_B\|\pi_B-\nu_{B,M}\|_{\ell^1}\le\varepsilon/2+2(K+1)/M<\varepsilon.
\]
As in the proof of Theorem~\ref{thm:weightedDistance}, with $E_B$ in place of $B$ in the range of $r_B$, let $g_1,\ldots,g_M$ be the corresponding proper retractions and $Q_M=M^{-1}\sum_{\ell=1}^M C_{g_\ell}^{**}$. Then $Q_M\in\mathcal P_M^{\rm eq}$ and $\|Q_M-P^{**}\|<\varepsilon$. Thus $P^{**}\in\mathcal P_{\mathrm{ret}}$ and, by Theorem~\ref{thm:weightedDistance}, $\|C_h^{**}-P^{**}\|_w=2s_0$.
\end{proof}

\begin{theorem}\label{thm:nonminimum-example}
There exist a proper map $h:\N\to\N$ and a strictly positive $w\in\ell^\infty\setminus c_0$ such that
\[
 \dist_w(C_h^{**},\mathcal P_{\mathrm{ret}})=2<\|C_h^{**}-Q\|_w\quad(Q\in\mathcal P_{\mathrm{ret}}).
\]
The following two examples have this property.
\begin{enumerate}[label=(\roman*)]
\item For $h(i)=i+1$ and $w_i=1+2^{-i}$, $\mathcal B_1=\{\N\setminus\{1\}\}$ and $s_0=1$. For every pre-Markov projection $Q:c_0\to c_0$, $\|C_h^{**}-Q^{**}\|_w>2$, while $\dist_w(C_h^{**},\Fret)=15/11$.
\item For $n\ge2$, let $E_n=\{n(n-1)/2,\ldots,n(n+1)/2-1\}=\{b_{n,1},\ldots,b_{n,n}\}$, where $b_{n,1}<\cdots<b_{n,n}$. For the map $h$, $h(b_{n,j})=b_{n,j+1}$ for $1\le j<n$, $h(b_{n,n})=b_{n,1}$ and $w_i=n/(n-1)$ for $i\in E_n$. The operator $P:c_0\to c_0$ is given by $(Px)_i=n^{-1}\sum_{t\in E_n}x_t$ for $i\in E_n$. Then $s_0=1$, $\mathcal B_1=\{E_n:n\ge2\}$ and $\eta_K=1$ for every $K\ge1$. Also, $\|C_h^{**}-P^{**}\|_w=2$ and $P^{**}\notin\Fret$.
\end{enumerate}
\end{theorem}
\begin{proof}
(i) At $s=1$, $\alpha_1(j)=1/(2^{j-1}+1)$ and $\sum_{j\ge2}\alpha_1(j)<1$. For $0<s<1$, $\alpha_s(j)>1-s$ for $j\ge2$, and hence $\sum_{j\ge2}\alpha_s(j)=\infty$. Thus $s_0=1$. If a pre-Markov projection $Q:c_0\to c_0$ satisfies $\|C_h^{**}-Q^{**}\|_w\le2$, then $q_i(i+1)\ge1-(1+2^{-i})^{-1}>0$ for every $i\ge1$. By Lemma~\ref{lem:idempotent}, $\{2,3,\ldots\}\subseteq F_\gamma$ for some $\gamma\in\Gamma$, contrary to $\operatorname{card}(F_\gamma)<\infty$.

For $R\in\Fret$, as in Section~\ref{sec:ordinary}, we have $(Re_2)_1+(Re_3)_2\le1$. Hence
\[
 \|C_h^{**}-R\|_w\ge\frac{2w_1w_2}{w_1+w_2}=\frac{15}{11}.
\]
For $g_o,g_e$ as in Section~\ref{sec:ordinary}, $\|C_h^{**}-(6C_{g_o}^{**}+5C_{g_e}^{**})/11\|_w=15/11$.

(ii) For $t\in E_n$, $\alpha_1(t)=1/n$. For $0<s<1$, $\sum_{t\in E_n}\alpha_s(t)=n-s(n-1)>1$. Thus $s_0=1$. Since $\eta_K=\sup_{n\ge2}(1-\min\{K,n\}/n)=1$, Theorem~\ref{thm:weightedMinimumExistence} gives $\|C_h^{**}-Q\|_w>2$ for every $Q\in\mathcal P_{\mathrm{ret}}$. The operator $P$ defined in (ii) is a pre-Markov projection and $\|C_h^{**}-P^{**}\|_w=2\sup_{n\ge2}\frac{n}{n-1}(1-\frac1n)=2$.

For $u_n=n^{-1}\sum_{t\in E_n}\delta_t$ and $q\in\ell^1_+$ with $\|q\|_{\ell^1}=1$ and $\operatorname{card}(\supp q)\le M$, $\|u_n-q\|_{\ell^1}\ge2(1-M/n)$. For $R\in\co(\Rret)$, we choose $M$ with $\operatorname{card}(\supp R_i)\le M$ for every $i\in\N$. Thus
\[
 \|P^{**}-R\|\ge\sup_{n\ge2}2(1-M/n)=2.
\]
Hence $P^{**}\notin\Fret$.
\end{proof}

We now compare with retractions that are not necessarily proper. For an arbitrary map $g:\N\to\N$, let $C_g$ denote the operator on $\ell^\infty$ given by $(C_gx)_i=x_{g(i)}$. For proper $g$, this operator is the second adjoint of the composition operator on $c_0$. $\mathcal F_{\mathrm M}=\overline{\co\{C_g:g^2=g\}}^{\|\cdot\|}$ and $\mathcal P_{\mathrm M}=\{Q\in\mathcal F_{\mathrm M}:Q^2=Q\}$. A positive operator $Q:\ell^\infty\to\ell^\infty$ is Markov if and only if $Q\mathbf1=\mathbf1$. The adjoint map from $\mathcal L(\ell^1)$ into $\mathcal L(\ell^\infty)$ is a linear isometry whose range consists of all weak-star continuous operators on $\ell^\infty$. Since each $C_g$ is weak-star continuous and Markov, every $Q\in\mathcal F_{\mathrm M}$ has these properties. For $Q\in\mathcal F_{\mathrm M}$, $q_i=Q_i$ as above. Then $q_i\in\ell^1_+$, $\|q_i\|_{\ell^1}=1$ and $(Qx)_i=\langle q_i,x\rangle$ for $x\in\ell^\infty$. For $Q\in\mathcal P_{\mathrm M}$, the proof of Lemma~\ref{lem:idempotent} applies without the condition $\operatorname{card}(F_\gamma)<\infty$. The lower bound in Theorem~\ref{thm:weightedDistance} does not require $\operatorname{card}(F_\gamma)<\infty$. Since $\mathcal P_{\mathrm{ret}}\subseteq\mathcal P_{\mathrm M}$, for every proper $h$
\[
 \dist_w(C_h^{**},\mathcal P_{\mathrm M})=\dist_w(C_h^{**},\mathcal P_{\mathrm{ret}})=2s_0(h,w).
\]

For $h^2\ne h$, as in the proof of Theorem~\ref{thm:weightedMinimumExistence},
\[
 \exists Q\in\mathcal P_{\mathrm M}:\|C_h^{**}-Q\|_w=2s_0\quad\Longleftrightarrow\quad\lim_{K\to\infty}\eta_K=0.
\]
For sufficiency, let $\pi_B$ be as in \eqref{eq:classUnitVector}, including infinite $B$. The vectors $\nu_{B,M}$ and the corresponding retractions $g_\ell$ are as in the proof of Theorem~\ref{thm:weightedMinimumExistence}, without the properness condition. The same construction on $\ell^\infty$ gives $Q\in\mathcal P_{\mathrm M}$ with $\|C_h^{**}-Q\|_w=2s_0$.

For $h$ and $w$ as in Theorem~\ref{thm:nonminimum-example}(i), let $\pi$ be as in \eqref{eq:classUnitVector}, with $B=\N\setminus\{1\}$ and $b_B=2$. Let $Sx=\langle\pi,x\rangle\mathbf1$ for $x\in\ell^\infty$. For $g_j(i)=j$, $g_j^2=g_j$ and $S=\sum_{j\ge2}\pi(j)C_{g_j}$, where the series converges in operator norm. Hence $S\in\mathcal F_{\mathrm M}$ and $S^2=S$. Since $\pi(i+1)\ge\alpha_1(i+1)$, $\|C_h^{**}-S\|_w\le2$. By Theorem~\ref{thm:weightedDistance} and the equality of distances to $\mathcal P_{\mathrm M}$ and $\mathcal P_{\mathrm{ret}}$, $\|C_h^{**}-S\|_w=2$. However, $Se_2=\pi(2)\mathbf1\notin c_0$.

For $h(i)=1$, $C_h\in\mathcal P_{\mathrm M}$. For $Q\in\Fret$, $Q\mathbf1=\mathbf1$ and $Qe_1\in c_0$. For $x=2e_1-\mathbf1$, $2\ge\|C_h-Q\|\ge2\|\mathbf1-Qe_1\|_\infty=2$. Thus $D_h=1$ and
\[
 \dist(C_h,\Fret)=\dist(C_h,\mathcal P_{\mathrm{ret}})=2,\quad \dist(C_h,\mathcal P_{\mathrm M})=0.
\]
The equality in Theorem~\ref{thm:ordinaryDistance} does not extend to arbitrary maps.

\section{Convex combinations with a fixed number of terms}\label{sec:finite}

For $s\ge0$, $T_s$, $a(t)$, $\alpha_s(t)$ and $\mathcal B_s$ are as in Section~\ref{sec:weighted}, with the same definitions at $s=0$. $\mathbb N_0=\{0,1,2,\ldots\}$. For $m\in\N$ and $t\in T_s$, $n_{m,s}(t)=\lceil m\alpha_s(t)\rceil$, where $\lceil x\rceil=\min\{k\in\mathbb Z:k\ge x\}$.

\begin{theorem}\label{thm:finiteCombinations}
Let $h:\N\to\N$ be proper, $w\in\ell^\infty$ with $w_i>0$ for every $i$, and $m\in\N$. For $s>0$, the following are equivalent:

(i) There exists $Q\in\mathcal P_m^{\rm eq}$ such that $\|C_h^{**}-Q\|_w\le2s$.
\begin{equation}
\text{(ii)}\quad \sum_{t\in B}n_{m,s}(t)\le m\qquad(B\in\mathcal B_s).
\label{eq:equal-coefficients-condition}
\end{equation}
Let $s_m^{\rm eq}=s_m^{\rm eq}(h,w)=\inf\{s>0:\text{(ii) holds}\}$. Then
\[
\dist_w(C_h^{**},\mathcal P_m^{\rm eq})=2s_m^{\rm eq},
\]
and there exists $Q_m\in\mathcal P_m^{\rm eq}$ such that $\|C_h^{**}-Q_m\|_w=2s_m^{\rm eq}$.

For $\lambda=(\lambda_1,\ldots,\lambda_m)\in[0,1]^m$ with $\sum_{\ell=1}^m\lambda_\ell=1$, there exist proper retractions $g_1,\ldots,g_m$ such that $Q=\sum_{\ell=1}^m\lambda_\ell C_{g_\ell}^{**}\in\mathcal P_{\mathrm{ret},m}$ and $\|C_h^{**}-Q\|_w\le2s$ if and only if, for every $B\in\mathcal B_s$, there is a partition $(J_{B,t})_{t\in B}$ of $\{1,\ldots,m\}$ satisfying
\begin{equation}
\sum_{\ell\in J_{B,t}}\lambda_\ell\ge\alpha_s(t)\qquad(t\in B).
\label{eq:common-coefficient-condition}
\end{equation}
Here and below, a partition of $\{1,\ldots,m\}$ may contain empty sets. Let $\Delta_m=\{\lambda\in[0,1]^m:\sum_{\ell=1}^m\lambda_\ell=1\}$. The set $\mathcal S_m$ consists of all $s\ge0$ for which there exists $\lambda\in\Delta_m$ satisfying the preceding partition condition for every $B\in\mathcal B_s$. Then
\[
\dist_w(C_h^{**},\mathcal P_{\mathrm{ret},m})=2\min\mathcal S_m.
\]
\end{theorem}
\begin{proof}
For $Q=\sum_{\ell=1}^m\lambda_\ell C_{g_\ell}^{**}\in\mathcal P_{\mathrm{ret},m}$ with $\|C_h^{**}-Q\|_w\le2s$, as in the proof of Theorem~\ref{thm:weightedDistance}, $B\subseteq F_\gamma$ and $\pi_B(t)\ge\alpha_s(t)$ for $B\in\mathcal B_s$ and $t\in B$. If $\lambda_\ell=1/m$ for $1\le\ell\le m$, then $m\pi_B(t)\in\mathbb N_0$ and $m\ge\sum_{t\in B}m\pi_B(t)\ge\sum_{t\in B}n_{m,s}(t)$.

For $j_B,b_B\in B$, we write $J^0_{B,t}=\{\ell:g_\ell(j_B)=t\}$ for $t\in B$, $J_{B,t}=J^0_{B,t}$ for $t\ne b_B$ and $J_{B,b_B}=J^0_{B,b_B}\cup(\{1,\ldots,m\}\setminus\bigcup_{t\in B}J^0_{B,t})$. Then $(J_{B,t})_{t\in B}$ is a partition of $\{1,\ldots,m\}$ and $\sum_{\ell\in J_{B,t}}\lambda_\ell\ge q_{j_B}(t)=\pi_B(t)\ge\alpha_s(t)$.

Conversely, under \eqref{eq:equal-coefficients-condition}, let $N_B(t)\in\N$ with $N_B(t)\ge n_{m,s}(t)$ for $t\in B$ and $\sum_{t\in B}N_B(t)=m$. For coefficients satisfying \eqref{eq:common-coefficient-condition}, the sets $J_{B,t}$ are given. In both cases, $\operatorname{card}(B)\le m$. We take $r_B:\{1,\ldots,m\}\to B$ with $\operatorname{card}(r_B^{-1}(\{t\}))=N_B(t)$ in the first case and $r_B^{-1}(\{t\})=J_{B,t}$ in the second.

As in the proof of Theorem~\ref{thm:weightedDistance}, with $r=s$, the sets $I_B$ and the proper retractions $g_\ell$ are given by the same construction with $r_B$. For $Q=\sum_{\ell=1}^m\lambda_\ell C_{g_\ell}^{**}$, with $\lambda_\ell=1/m$ in the first case, $Q^2=Q$ and $q_i(h(i))\ge\alpha_s(h(i))\ge1-s/w_i$ for $i\in A_s$. For $i\notin A_s$, $w_i\le s$. Hence $\|C_h^{**}-Q\|_w\le2s$.

Suppose $s_j\downarrow s_*>0$. As in the paragraph preceding Theorem~\ref{thm:weightedMinimumExistence}, for every finite $F\subseteq B\in\mathcal B_{s_*}$, $F$ is contained in some $B_j\in\mathcal B_{s_j}$ for all sufficiently large $j$. If \eqref{eq:equal-coefficients-condition} holds at every $s_j$, then
\[
\sum_{t\in F}n_{m,s_*}(t)=\lim_{j\to\infty}\sum_{t\in F}n_{m,s_j}(t)\le m.
\]
Hence $\operatorname{card}(B)\le m$ and \eqref{eq:equal-coefficients-condition} holds at $s_*$. For arbitrary coefficients, $\operatorname{card}(B_j)\le m$, and hence $\operatorname{card}(F)\le m$. Thus $\operatorname{card}(B)\le m$. For $F=B$, $B\in\mathcal B_{s_j}$ for all sufficiently large $j$, since $B_j\subseteq B$.

We choose $\lambda^{(j)}\in\Delta_m$ satisfying \eqref{eq:common-coefficient-condition} at $s_j$ and a subsequence converging to $\lambda^*\in\Delta_m$. For each $B\in\mathcal B_{s_*}$, one partition occurs infinitely often along this subsequence. Thus
\[
\sum_{\ell\in J_{B,t}}\lambda_\ell^*\ge\alpha_{s_*}(t)\qquad(t\in B).
\]
If $s_*=0$, then $s_0=0$ and, by Theorem~\ref{thm:weightedDistance}, $h^2=h$. Each $B\in\mathcal B_0$ is a singleton $\{t\}$ with $\alpha_0(t)=1$. The choice $J_{B,t}=\{1,\ldots,m\}$ and $Q=C_h^{**}\in\mathcal P_m^{\rm eq}\subseteq\mathcal P_{\mathrm{ret},m}$ gives the distance.
\end{proof}

\begin{theorem}\label{thm:rateBound}
Let $h:\N\to\N$ be proper and let $0<w_i\le W<\infty$.
For every $m\ge1$,
\begin{equation}
0\le\dist_w(C_h^{**},\mathcal P^{\rm eq}_m)
      -2s_0(h,w)\le\frac{2s_0(h,w)}{m}.
 \label{eq:weighted-equal-coefficients-distance}
\end{equation}
\end{theorem}
\begin{proof}
The lower bound follows from Theorem~\ref{thm:weightedDistance}. For $h^2=h$, both distances are zero. Suppose $h^2\ne h$. We take $s=s_0(1+1/m)$ and write $x_t=s_0/a(t)$ for $t\in T_s$. If $T_s=\varnothing$, $\|C_h^{**}-I_{\ell^\infty}\|_w\le2s$.

For $B\in\mathcal B_s$, $B\subseteq B'$ for some $B'\in\mathcal B_{s_0}$. By \eqref{eq:class-sum-condition} at $s_0$, $\sum_{t\in B}(1-x_t)\le1$. Hence $k=\operatorname{card}(B)\le m$ since $x_t<m/(m+1)$, and $\sum_{t\in B}x_t\ge k-1$. Since $n_{m,s}(t)=m-\lfloor(m+1)x_t\rfloor$,
\[
\sum_{t\in B}\lfloor(m+1)x_t\rfloor>(m+1)\sum_{t\in B}x_t-k\ge m(k-1)-1.
\]
Thus $\sum_{t\in B}\lfloor(m+1)x_t\rfloor\ge m(k-1)$ and $\sum_{t\in B}n_{m,s}(t)\le m$. By Theorem~\ref{thm:finiteCombinations}, $\dist_w(C_h^{**},\mathcal P_m^{\rm eq})\le2s=2s_0(1+1/m)$.
\end{proof}

Since $s_0(h,w)\le W$, the upper bound in Theorem~\ref{thm:rateBound} is at most $2W/m$.

\begin{theorem}\label{thm:rateExample}
There exist a proper map $h:\N\to\N$ and $w\in\ell^\infty$ with $w_i>0$ for every $i$ such that, for every $m\ge1$,
\begin{equation}
\dist_w(C_h^{**},\mathcal P_{\mathrm{ret}})=2,\qquad \dist_w(C_h^{**},\mathcal P_m^{\rm eq})=2+\frac2m.\label{eq:rate-order-example}
\end{equation}
There exists a pre-Markov projection $P:c_0\to c_0$ with $P^{**}\in\mathcal P_{\mathrm{ret}}$ and $\|C_h^{**}-P^{**}\|_w=2$.
\end{theorem}
\begin{proof}
Let $(p_n)_{n\ge1}$ be an enumeration of $\mathbb Q\cap[1/3,2/3]$. For the map $h$, $h(2n-1)=2n$, $h(2n)=2n-1$, $w_{2n-1}=1/(1-p_n)$ and $w_{2n}=1/p_n$. Let $B_n=\{2n-1,2n\}$ and $\pi_n=(1-p_n)\delta_{2n-1}+p_n\delta_{2n}$. For $P:c_0\to c_0$ given by $(Px)_i=\langle\pi_n,x\rangle$ for $i\in B_n$, $P$ is pre-Markov, $P^2=P$ and $\|C_h^{**}-P^{**}\|_w=2$. As in the proof of Theorem~\ref{thm:weightedDistance}, we choose $Q_M\in\mathcal P_M^{\rm eq}$ with $\|P^{**}-Q_M\|\le2/M$. Hence $P^{**}\in\mathcal P_{\mathrm{ret}}$.

For $0<s<1$, $\alpha_s(2n-1)+\alpha_s(2n)=2-s>1$. At $s=1$, the sum is $1$. For $0<s\le1$, $\mathcal B_s=\{B_n:n\ge1\}$. Thus $s_0(h,w)=1$. By Theorems~\ref{thm:weightedDistance} and \ref{thm:rateBound}, $\dist_w(C_h^{**},\mathcal P_{\mathrm{ret}})=2$ and $\dist_w(C_h^{**},\mathcal P_m^{\rm eq})\le2+2/m$.

For $m\ge1$, we write $k=\lfloor m/2\rfloor$ and $p=(m-k)/(m+1)\in\mathbb Q\cap[1/3,2/3]$. There exists $n$ with $p_n=p$. For $0<s<1+1/m$, $B_n\in\mathcal B_s$, $m\alpha_s(2n-1)>k$ and $m\alpha_s(2n)>m-k-1$. Hence
\[
 n_{m,s}(2n-1)+n_{m,s}(2n)\ge m+1.
\]
By Theorem~\ref{thm:finiteCombinations}, $\dist_w(C_h^{**},\mathcal P_m^{\rm eq})\ge2+2/m$.
\end{proof}

For $m\ge1$, let $h(i)=i+1$ for $1\le i\le m$, $h(m+1)=1$ and $h(i)=i$ for $i>m+1$. Then $D_h=m+1$. By Theorems~\ref{thm:ordinaryDistance} and \ref{thm:ordinaryFiniteDistance}, $\dist(C_h^{**},\mathcal P_{\mathrm{ret}})=2m/(m+1)$ and $\dist(C_h^{**},\mathcal P_m^{\rm eq})=2$. Hence
\[
 \dist(C_h^{**},\mathcal P_m^{\rm eq})=(1+1/m)\dist(C_h^{**},\mathcal P_{\mathrm{ret}}).
\]

\section{Weighted distances for $w\in c_0$}\label{sec:vanishing}

For $w\in c_0$ and $s>0$, $A_s$ is finite.

\begin{theorem}\label{thm:finiteWeights}
Let $h:\N\to\N$ be proper and $w\in c_0$ with $w_i>0$ for every $i$. Suppose $h^2\ne h$. There exists $i_0$ with $h^2(i_0)\ne h(i_0)$. For such an $i_0$, let $j_0=h(i_0)$ and $\beta=w_{i_0}w_{j_0}/(w_{i_0}+w_{j_0})$. Then $s_0(h,w)\ge\beta>0$. Let $N$ satisfy $\sup_{i>N}w_i<\beta$. For $s\ge\beta$, $\mathcal B_s$, $\alpha_s(t)$ and conditions \eqref{eq:class-sum-condition} and \eqref{eq:equal-coefficients-condition} are determined by $\{(i,h(i),w_i):1\le i\le N\}$. Both $s_0(h,w)$ and $s_m^{\rm eq}(h,w)$ are determined by finitely many inequalities. If $w_1,\ldots,w_N\in\mathbb Q$, then $s_0(h,w),s_m^{\rm eq}(h,w)\in\mathbb Q$.

For $n\in\N$, $h_n(i)=h(i)$ for $i\le n$ and $h_n(i)=i$ for $i>n$. For every nonempty $\mathcal A\subseteq\mathcal L(\ell^\infty)$,
\begin{equation}\label{eq:finite-truncation-distance-bound}
|\dist_w(C_h^{**},\mathcal A)-\dist_w(C_{h_n}^{**},\mathcal A)|\le2\sup_{i>n}w_i.
\end{equation}
\end{theorem}
\begin{proof}
As in the proof of Theorem~\ref{thm:weightedDistance}, $s_0(h,w)\ge\beta$. For $s\ge\beta$, $A_s\subseteq\{1,\ldots,N\}$ and $a(t)=\max\{w_i:i\in A_s,\ h(i)=t\}$ for $t\in T_s$. We write $\{\beta\}\cup\{w_i:1\le i\le N,\ w_i\ge\beta\}=\{b_1,\ldots,b_d\}$, where $\beta=b_1<\cdots<b_d$, and $b_{d+1}=\infty$. For $s\in[b_j,b_{j+1})$, $1\le j\le d$, $A_s=A_{b_j}$ and $\mathcal B_s=\mathcal B_{b_j}$. For $B\in\mathcal B_s$, let $r_B=(\operatorname{card}(B)-1)/\sum_{t\in B}a(t)^{-1}$. Then $\sum_{t\in B}\alpha_s(t)\le1$ if and only if $s\ge r_B$.

Suppose $w_1,\ldots,w_N\in\mathbb Q$. Since $\beta<\min\{w_{i_0},w_{j_0}\}$, $i_0,j_0\le N$. Thus $\beta,b_j,r_B\in\mathbb Q$ for $1\le j\le d$ and $B\in\mathcal B_s$, $s\ge\beta$. By Theorem~\ref{thm:weightedDistance}, $s_0(h,w)\in\{b_1,\ldots,b_d\}\cup\{r_B:B\in\mathcal B_s,\ s\ge\beta\}\subseteq\mathbb Q$. On each interval $[b_j,b_{j+1})$, $n_{m,s}(t)$ can change only at $s=a(t)(1-r/m)$, $r\in\{0,\ldots,m\}$. By Theorem~\ref{thm:finiteCombinations}, $s_m^{\rm eq}(h,w)\in\mathbb Q$.

Since $\|C_h^{**}-C_{h_n}^{**}\|_w\le2\sup_{i>n}w_i$, we obtain \eqref{eq:finite-truncation-distance-bound} by the triangle inequality.
\end{proof}

\begin{theorem}\label{thm:rationalCoefficients}
Let $h:\N\to\N$ be proper with $h^2\ne h$ and $w\in c_0$ with $w_i>0$ for every $i$. The following are equivalent:
\begin{enumerate}[label=(\roman*)]
\item There exist $m\ge1$ and $Q\in\mathcal P_m^{\rm eq}$ such that $\|C_h^{**}-Q\|_w=2s_0$.
\item For every $B\in\mathcal B_{s_0}$ with $\sum_{v\in B}\alpha(v)=1$, $\alpha(t)\in\mathbb Q$ for every $t\in B$.
\end{enumerate}
There exist $m\ge1$ and $Q\in\mathcal P_{\mathrm{ret},m}$ such that $\|C_h^{**}-Q\|_w=2s_0$. If (i) holds, then
\begin{equation}\label{eq:equal-coefficients-minimum}
m_0=\min\left\{m\ge1:\sum_{t\in B}n_{m,s_0}(t)\le m\quad(B\in\mathcal B_{s_0})\right\}
\end{equation}
is the minimum number of terms with equal coefficients.
\end{theorem}
\begin{proof}
By Theorem~\ref{thm:finiteWeights}, $\operatorname{card}(T_{s_0})<\infty$. Suppose (i) holds. By Theorem~\ref{thm:finiteCombinations}, for $B\in\mathcal B_{s_0}$,
\[
1\ge\frac1m\sum_{t\in B}\lceil m\alpha(t)\rceil\ge\sum_{t\in B}\alpha(t).
\]
If $\sum_{t\in B}\alpha(t)=1$, then $m\alpha(t)=\lceil m\alpha(t)\rceil$ for every $t\in B$.

Suppose (ii) holds. Since $T_{s_0}$ is finite, there exists $m\ge1$ such that $m\alpha(t)\in\N$ for $t\in B$ whenever $\sum_{v\in B}\alpha(v)=1$, and $\operatorname{card}(B)/m\le1-\sum_{v\in B}\alpha(v)$ whenever $\sum_{v\in B}\alpha(v)<1$. For every $B\in\mathcal B_{s_0}$, we obtain $\sum_{t\in B}\lceil m\alpha(t)\rceil\le m$. By Theorems~\ref{thm:weightedDistance} and~\ref{thm:finiteCombinations}, there exists $Q\in\mathcal P_m^{\rm eq}$ with $\|C_h^{**}-Q\|_w=2s_0$.

For arbitrary coefficients, we take $\pi_B$ as in \eqref{eq:classUnitVector}. Let $\mathcal B=\mathcal B_{s_0}$, $\Lambda=\prod_{B\in\mathcal B}B$ and $\lambda_\varphi=\prod_{B\in\mathcal B}\pi_B(\varphi(B))$ for $\varphi\in\Lambda$. Then $\sum_{\varphi\in\Lambda}\lambda_\varphi=1$ and
\[
\sum_{\substack{\varphi\in\Lambda\\\varphi(B)=t}}\lambda_\varphi=\pi_B(t)\ge\alpha(t).
\]
By Theorem~\ref{thm:finiteCombinations}, there exists $Q\in\mathcal P_{\mathrm{ret},m}$ with $m=\operatorname{card}(\Lambda)$ and $\|C_h^{**}-Q\|_w=2s_0$. Equation \eqref{eq:equal-coefficients-minimum} also follows from Theorem~\ref{thm:finiteCombinations}.
\end{proof}

\begin{corollary}\label{cor:vanishingWeightsMinimum}
Let $h:\N\to\N$ be proper. Let $w\in c_0$ satisfy $w_i>0$ for every $i$. Then there exists $Q\in\mathcal P_{\mathrm{ret}}$ such that $\|C_h^{**}-Q\|_w=\dist_w(C_h^{**},\mathcal P_{\mathrm{ret}})$.
\end{corollary}
\begin{proof}
If $h^2=h$, we take $Q=C_h^{**}$. Otherwise, the result follows from Theorem~\ref{thm:rationalCoefficients}.
\end{proof}

\begin{theorem}\label{thm:twoIndexDistance}
For $0<p<1$, let $h$ be given by $h(1)=2$, $h(2)=1$, $h(i)=i$ for $i\ge3$, and $w_1=1/(1-p)$, $w_2=1/p$, $w_i=2^{-i}$ for $i\ge3$. Then $\dist_w(C_h^{**},\mathcal P_{\mathrm{ret}})=2$ and there exists $Q\in\mathcal P_{\mathrm{ret},2}$ such that $\|C_h^{**}-Q\|_w=2$.

For $m\ge1$, let $\theta_m=m(1-p)-\lfloor m(1-p)\rfloor$ and $d_m^{\rm eq}(h,w)=\dist_w(C_h^{**},\mathcal P_m^{\rm eq})$. Then
\begin{equation}\label{eq:two-point-exact-distance}
d_m^{\rm eq}(h,w)=2+\frac2m\min\left\{\frac{\theta_m}{p},\frac{1-\theta_m}{1-p}\right\}.
\end{equation}
For $p=a/b$, where $a,b\in\N$ and $\gcd(a,b)=1$, $d_m^{\rm eq}(h,w)=2\iff b\mid m$. For $p\notin\mathbb Q$, $d_m^{\rm eq}(h,w)>2$ for every $m\ge1$ and
\begin{equation}\label{eq:irrational-weight-asymptotics}
\liminf_{m\to\infty}m(d_m^{\rm eq}-2)=0,\qquad\limsup_{m\to\infty}m(d_m^{\rm eq}-2)=2.
\end{equation}
\end{theorem}
\begin{proof}
For $0<s\le1$, $\{1,2\}\in\mathcal B_s$ and $\alpha_s(1)+\alpha_s(2)=2-s$. Since $\mathcal B_1=\{\{1,2\}\}$, $s_0=1$. At $s=1$, $\alpha_1(1)=1-p$ and $\alpha_1(2)=p$. By Theorem~\ref{thm:finiteCombinations}, we obtain $Q\in\mathcal P_{\mathrm{ret},2}$ with $\|C_h^{**}-Q\|_w=2$.

For $1\le s<\min\{w_1,w_2\}$, Theorem~\ref{thm:finiteCombinations} gives $d_m^{\rm eq}(h,w)\le2s$ if and only if there exists $k\in\{0,\ldots,m\}$ such that $k/m\ge1-sp$ and $1-k/m\ge1-s(1-p)$. For $s\ge\min\{w_1,w_2\}$, $T_s$ has at most one element, so \eqref{eq:equal-coefficients-condition} holds. Since $\min_{0\le k\le m}f_{m,p}(k)\le2\min\{w_1,w_2\}$ for $f_{m,p}(k)=2\max\{k/(m(1-p)),(m-k)/(mp)\}$ (take $k=0$ or $k=m$),
\[
d_m^{\rm eq}(h,w)=2\min_{k\in\{0,\ldots,m\}}\max\left\{\frac{k}{m(1-p)},\frac{m-k}{mp}\right\}.
\]
The minimum occurs at one of $k=\lfloor m(1-p)\rfloor$ and $k=\lceil m(1-p)\rceil$. We substitute these two values and obtain \eqref{eq:two-point-exact-distance}. Thus $d_m^{\rm eq}(h,w)=2\iff m(1-p)\in\mathbb Z$. For $p\notin\mathbb Q$, $(\theta_m)$ is dense in $[0,1]$. The function $2\min\{\theta/p,(1-\theta)/(1-p)\}$ has minimum $0$ and maximum $2$ on $[0,1]$, which gives \eqref{eq:irrational-weight-asymptotics}.
\end{proof}

\begin{theorem}\label{thm:arbitraryWeights}
Let $h:\N\to\N$ be proper with $h^2\ne h$, $w\in c_0$ with $w_i>0$ for every $i$, and $m\in\N$. With $i_0,j_0,\beta,N$ as in Theorem~\ref{thm:finiteWeights}, let $U=\max_{1\le i\le N}w_i$ and $d_m^{\rm arb}(h,w)=\dist_w(C_h^{**},\mathcal P_{\mathrm{ret},m})$. As in the proof of Theorem~\ref{thm:finiteWeights}, $\{\beta,w_1,\ldots,w_N\}\cap[\beta,U]=\{b_0,\ldots,b_L\}$, where $\beta=b_0<\cdots<b_L=U$. For $0\le j<L$, $\mathcal C_j=\mathcal B_{b_j}$. Then $\mathcal B_s=\mathcal C_j$ for $s\in[b_j,b_{j+1})$.

For $0\le j<L$, let $\Phi_j=\prod_{B\in\mathcal C_j}B^{\{1,\ldots,m\}}$. For $\phi=(\phi_B)_{B\in\mathcal C_j}\in\Phi_j$, let
\[
\begin{split}
E_{j,\phi}=\bigg\{(s,\lambda)\in[b_j,b_{j+1}]\times\Delta_m:\ &\sum_{\ell:\phi_B(\ell)=t}\lambda_\ell+\frac{s}{a(t)}\ge1\\
& (B\in\mathcal C_j,\ t\in B)\bigg\}.
\end{split}
\]
Then
\begin{equation}\label{eq:weighted-arbitrary-count-distance}
d_m^{\rm arb}(h,w)=2\min_{\substack{0\le j<L,\ \phi\in\Phi_j\\ E_{j,\phi}\ne\varnothing}}\min_{(s,\lambda)\in E_{j,\phi}}s.
\end{equation}
There exists $Q\in\mathcal P_{\mathrm{ret},m}$ such that $\|C_h^{**}-Q\|_w=d_m^{\rm arb}(h,w)$. If $w_1,\ldots,w_N\in\mathbb Q$, then $d_m^{\rm arb}(h,w)\in\mathbb Q$.
\end{theorem}
\begin{proof}
By Theorems~\ref{thm:weightedDistance} and~\ref{thm:finiteWeights}, $\beta\le s_0(h,w)\le d_m^{\rm arb}(h,w)/2\le\|C_h^{**}-I_{\ell^\infty}\|_w/2\le U$. For $s\in[b_j,b_{j+1})$, Theorem~\ref{thm:finiteCombinations} gives $d_m^{\rm arb}(h,w)\le2s$ if and only if $(s,\lambda)\in E_{j,\phi}$ for some $\phi\in\Phi_j$ and $\lambda\in\Delta_m$.

For $(s,\lambda)\in E_{j,\phi}$, as in the proof of Theorem~\ref{thm:finiteCombinations}, we take $I_B$ at $b_j$, $r_B=\phi_B$ and the corresponding $Q\in\mathcal P_{\mathrm{ret},m}$. For $i\in A_s\subseteq A_{b_j}$, $q_i(h(i))\ge1-s/a(h(i))\ge1-s/w_i$. For $i\notin A_s$, $w_i\le s$. Hence $\|C_h^{**}-Q\|_w\le2s$. Since $a(t)\le U$ for $t\in T_{b_{L-1}}$, $(U,\lambda)\in E_{L-1,\phi}$ for every $\lambda\in\Delta_m$ and $\phi\in\Phi_{L-1}$. This gives \eqref{eq:weighted-arbitrary-count-distance}. Each $E_{j,\phi}$ is compact. Since there are finitely many such sets and at least one is nonempty, the minimum exists. The preceding construction gives the required $Q$.

If $w_1,\ldots,w_N\in\mathbb Q$, then $\beta,b_j,a(t)\in\mathbb Q$. By eliminating $\lambda_1,\ldots,\lambda_m$ from the linear inequalities defining $E_{j,\phi}$, we obtain $\min_{(s,\lambda)\in E_{j,\phi}}s\in\mathbb Q$ whenever $E_{j,\phi}\ne\varnothing$. Hence $d_m^{\rm arb}(h,w)\in\mathbb Q$.
\end{proof}

\section{Applications to positive isometries}\label{sec:positiveIsometries}
Let $h:\N\to\N$ be bijective. Then $C_h:c_0\to c_0$ is a positive surjective isometry. For $0\le p\le1$, $A_p=(1-p)I_{c_0}+pC_h$. For $h=\mathrm{id}$, $A_p^{**}=I_{\ell^\infty}$. For $h\ne\mathrm{id}$, $D=D_h$ as in Section~\ref{sec:ordinary}. Since $h$ is bijective, $D=\sup_{i\in V_h}\operatorname{card}\{h^k(i):k\in\mathbb Z\}$. With $1/D=0$ for $D=\infty$, $b(p,D)=2(1-\min\{1-p,1/D\}-\min\{p,1/D\})$.

\begin{theorem}\label{thm:operatorAOrdinary}
Let $h:\N\to\N$ be a bijection different from the identity, and let $0\le p\le1$. Then
\begin{equation}\label{eq:operatorAOrdinary}
\dist(A_p^{**},\mathcal P_{\mathrm{ret}})=\min\{2p,b(p,D)\}.
\end{equation}
For every $m\ge1$,
\begin{equation}\label{eq:operatorAFinite}
\dist(A_p^{**},\mathcal P_{\mathrm{ret},m})=\begin{cases}\min\{2p,b(p,D)\},&D\le m,\\2p,&D>m.\end{cases}
\end{equation}
In both cases there is a projection giving the distance.
\end{theorem}
\begin{proof}
Since $\|A_p^{**}-I_{\ell^\infty}\|=2p$, we consider $Q\in\mathcal P_{\mathrm{ret}}$ with $d=\|A_p^{**}-Q\|<2p$. For $i\in V_h$, $q_i(h(i))\ge p-d/2>0$. As in the proof of Theorem~\ref{thm:ordinaryDistance}, each $B\in\mathcal B_h$ is contained in some $F_\gamma$. Thus $n=\operatorname{card}(B)<\infty$, $h(B)=B$ and $q_i=\pi_\gamma$ for $i\in B$. For $i\in B$, $1-d/2\le\min\{1-p,\pi_\gamma(i)\}+\min\{p,\pi_\gamma(h(i))\}$. Since $h(B)=B$ and $\sum_{i\in B}\pi_\gamma(i)\le1$,
\[
n(1-d/2)\le\min\{n(1-p),1\}+\min\{np,1\}.
\]
For $D=\infty$, the inequality for arbitrarily large $n$ gives $d\ge2$, a contradiction. For $D<\infty$, the inequality with $n=D$ gives $d\ge b(p,D)$. If $Q\in\mathcal P_{\mathrm{ret},m}$, then $D\le m$ by the proof of Theorem~\ref{thm:ordinaryFiniteDistance}.

For $D<\infty$, we take $Q$ as in the proof of Theorem~\ref{thm:ordinaryDistance}. Then $q_i(i),q_i(h(i))\ge1/D$ for $i\in V_h$ and $q_i=\delta_i$ otherwise. Hence $\|A_p^{**}-Q\|\le b(p,D)$. The operators $Q$ and $I_{\ell^\infty}$ give the required upper bounds.
\end{proof}

For $0\le p_i\le1$, $i\in\N$, $A:c_0\to c_0$ is as in Section~\ref{sec:introduction}. Let $w\in\ell^\infty$ with $w_i>0$ for every $i$. For $s\ge0$, let $J_s=\{i\in V_h:w_ip_i>s\}$ and $\mathcal C_s=\N/{\approx_s}$, where $\approx_s$ is the smallest equivalence relation on $\N$ with $i\approx_s h(i)$ for $i\in J_s$.

Suppose $P:c_0\to c_0$ is a pre-Markov projection with $\|A^{**}-P^{**}\|_w\le2s$. With $F_\gamma,\pi_\gamma$ as in Lemma~\ref{lem:idempotent}, let $R=\bigcup_{\gamma\in\Gamma}F_\gamma$, with $q_i$ as in the lemma. For $i\in J_s$, $q_i(h(i))\ge p_i-s/w_i>0$. Thus $h(J_s)\subseteq R$, and $i\in J_s\cap F_\gamma$ implies $h(i)\in F_\gamma$.

For $B\in\mathcal C_s$ with $\operatorname{card}(B)>1$ and $B\subseteq h(J_s)$, the preceding implication gives $B\subseteq F_\gamma$ for some $\gamma\in\Gamma$. Since $h^{-1}(B)\subseteq B\cap J_s$ and $h$ is bijective, $B\subseteq J_s$ and $h(B)=B$. By the definition of $\mathcal C_s$, $B=\{h^r(b):0\le r<n\}$ for $b\in B$, where $n=\operatorname{card}(B)$.

If $\operatorname{card}(B)>1$ and $b\in B\setminus h(J_s)$, then $b\in J_s$. Let $n=1+\min\{r\in\mathbb N_0:h^r(b)\notin J_s\}$, with $n=\infty$ if the set is empty. For $h(b)\in F_\gamma$, induction gives $h^r(b)\in F_\gamma$ for $1\le r<n$. For $0\le r<t<n$, $h^r(b)=h^t(b)$ implies $b=h^{t-r}(b)\in h(J_s)$, a contradiction. Thus $n\le1+\operatorname{card}(F_\gamma)<\infty$. For $E=\{h^r(b):0\le r<n\}$, $E\subseteq B$ and $i\in E\iff h(i)\in E$ for $i\in J_s$, by injectivity of $h$, $b\notin h(J_s)$ and $h^{n-1}(b)\notin J_s$. Hence $B=E$. If $b\in R$, then $b\in F_\gamma$.

In both cases, $B=\{h^r(b):0\le r<n\}$ for some $b\in B$, where $n=\operatorname{card}(B)$ and $B\cap R\subseteq F_\gamma$. Let $\pi=\pi_\gamma$ and $D_B=B\cap R$. Let $j_B\in D_B$, with $j_B=i$ if $i\in B$ and $h(i)\notin B$. Such an $i$ is $h^{n-1}(b)\in D_B$. As in \eqref{eq:classUnitVector}, let
\[
z=\sum_{j\in D_B}\pi(j)\delta_j+\left(1-\sum_{j\in D_B}\pi(j)\right)\delta_{j_B}.
\]
Then $z\in\ell^1_+$, $\|z\|_{\ell^1}=1$ and $\supp z\subseteq D_B$. For $i,h(i)\in B$ and $i\in R$, $z_i\ge q_i(i)$ and $z_{h(i)}\ge q_i(h(i))$, so
\begin{equation}\label{eq:operatorAOverlap}
\min\{1-p_i,z_i\}+\min\{p_i,z_{h(i)}\}\ge1-s/w_i.
\end{equation}
If $i\in B\setminus R$, then $i=b$, $q_i(i)=0$ and $q_i(h(i))\le\pi(h(i))\le z_{h(i)}$. Hence \eqref{eq:operatorAOverlap} holds. If $h(i)\notin B$, then $i=j_B\in R\setminus J_s$, $z_i\ge\pi(i)+\pi(h(i))\ge1-s/w_i$ and $1-p_i\ge1-s/w_i$. For $B=\{i\}$, $z^B=\delta_i$. Since $h(i)=i$ or $w_ip_i\le s$, $w_i\|(A^{**})_i-\delta_i\|_{\ell^1}\le2s$.

For $\operatorname{card}(B)>1$, $z^B=z$ as above. Since each $B$ is finite, the operator $\widetilde P:c_0\to c_0$ given by $(\widetilde Px)_i=\langle z^B,x\rangle$ for $i\in B\in\mathcal C_s$ is pre-Markov, $\widetilde P^2=\widetilde P$ and $\|A^{**}-\widetilde P^{**}\|_w\le2s$.

Suppose $P^{**}=\sum_{v=1}^m\lambda_v C_{g_v}^{**}$ is a convex combination with $g_v$ proper retractions. For $\operatorname{card}(B)>1$, let $i_0\in D_B$ and $I_j=\{v:g_v(i_0)=j\}$. As in the proof of Theorem~\ref{thm:finiteCombinations}, let $J_{B,j}=I_j$ for $j\in D_B\setminus\{j_B\}$, $J_{B,j_B}=I_{j_B}\cup\bigcup_{j\notin D_B}I_j$ and $J_{B,j}=\varnothing$ for $j\in B\setminus D_B$. For $B=\{i\}$, $J_{B,i}=\{1,\ldots,m\}$. Then $z_j^B=\sum_{v\in J_{B,j}}\lambda_v$ for $j\in B$. As in the proof of Theorem~\ref{thm:finiteCombinations}, the proper retractions $\widetilde g_v$ given by $\widetilde g_v(i)=j$ for $i\in B$ and $v\in J_{B,j}$ satisfy $\widetilde P^{**}=\sum_{v=1}^m\lambda_v C_{\widetilde g_v}^{**}$.

Let $\mathcal B$ be a partition of $\N$ into nonempty finite sets and $L\in\N$. For each $B\in\mathcal B$, let $z^B\in\ell^1_+$ with $\|z^B\|_{\ell^1}=1$, $\supp z^B\subseteq B$ and $\operatorname{card}(\supp z^B)\le L$. For $r\in\N$, let $k=\operatorname{card}(\supp z^B)$ and $a=r-\sum_{j\in B}\lfloor rz_j^B\rfloor$. There exists $E\subseteq\supp z^B$ with $\operatorname{card}(E)=a$ such that $rz_i^B-\lfloor rz_i^B\rfloor\ge rz_j^B-\lfloor rz_j^B\rfloor$ for $i\in E$ and $j\in B\setminus E$. For $n_j=\lfloor rz_j^B\rfloor+\mathbf1_E(j)$, $j\in B$, $\sum_{j\in B}n_j=r$. Since $\sum_{j\in E}(rz_j^B-\lfloor rz_j^B\rfloor)\ge a^2/k$,
\[
\sum_{j\in B}|z_j^B-n_j/r|\le\frac{2a(k-a)}{kr}.
\]
As in the proof of Theorem~\ref{thm:weightedDistance}, we take $f_B:\{1,\ldots,r\}\to B$ with $\operatorname{card}(f_B^{-1}(\{j\}))=n_j$ and the proper retractions $g_v(i)=f_B(v)$ for $i\in B$. For $P:c_0\to c_0$ given by $(Px)_i=\langle z^B,x\rangle$ for $i\in B\in\mathcal B$, and $Q_r=r^{-1}\sum_{v=1}^r C_{g_v}^{**}$, $P$ is pre-Markov, $P^2=P$, $Q_r\in\mathcal P_r^{\rm eq}$ and
\begin{equation}\label{eq:operatorARounding}
\|P^{**}-Q_r\|\le\frac{L}{2r},\qquad L\le3\implies\|P^{**}-Q_r\|\le\frac4{3r}.
\end{equation}
Thus $P^{**}\in\mathcal P_{\mathrm{ret}}$.

Suppose $p_i\le1/2$ for every $i$. For $B\in\mathcal C_s$ with $\operatorname{card}(B)\le3$, the following inequalities are used for $z\in\ell^1_+$ with $\supp z\subseteq B$ and $\|z\|_{\ell^1}=1$:
\begin{equation}\label{eq:operatorAIntervals}
\begin{aligned}
 z_i&\ge1-s/w_i &&(h(i)=i\text{ or }h(i)\notin B),\\
 z_i&\ge1-p_i-s/w_i &&(h(i)\in B,\ h(i)\ne i),\\
 z_{h(i)}&\ge p_i-s/w_i &&(h(i)\in B,\ h(i)\ne i),\\
 z_j&\le s/w_i &&(h(i)\in B\setminus\{i\},\ B\setminus\{i,h(i)\}=\{j\}).
\end{aligned}
\end{equation}
For $j\in B$, let $l_j=l_j(B,s)$ be the maximum of $0$ and the lower bounds for $z_j$ in \eqref{eq:operatorAIntervals}, and $u_j=u_j(B,s)$ the minimum of $1$ and the upper bounds for $z_j$ in \eqref{eq:operatorAIntervals}.

\begin{theorem}\label{thm:weightedDistanceForA}
Let $h:\N\to\N$ be bijective, $0\le p_i\le1/2$ ($i\in\N$), and let
$A$ and $w$ be as above. For $s\ge0$, there exists
$Q\in\mathcal P_{\mathrm{ret}}$ with $\|A^{**}-Q\|_w\le2s$ if and only if
for every $B\in\mathcal C_s$,
\begin{equation}\label{eq:operatorAFeasible}
 \operatorname{card}(B)\le3,\qquad
 l_j\le u_j\ (j\in B),\qquad
 \sum_{j\in B}l_j\le1\le\sum_{j\in B}u_j.
\end{equation}
The distance to $\mathcal P_{\mathrm{ret}}$ equals $2\min\{s\ge0:\text{\eqref{eq:operatorAFeasible} holds}\}$.

For $m\ge1$, there exists $Q\in\mathcal P_m^{\rm eq}$ with
$\|A^{**}-Q\|_w\le2s$ if and only if for every $B\in\mathcal C_s$,
\begin{equation}\label{eq:operatorAInteger}
\begin{gathered}
 \operatorname{card}(B)\le3,\qquad
 \lceil ml_j\rceil\le\lfloor mu_j\rfloor\quad(j\in B),\\
 \sum_{j\in B}\lceil ml_j\rceil\le m\le
 \sum_{j\in B}\lfloor mu_j\rfloor.
\end{gathered}
\end{equation}
The distance to $\mathcal P_m^{\rm eq}$ equals $2\min\{s\ge0:\text{\eqref{eq:operatorAInteger} holds}\}$. Also,
\begin{equation}\label{eq:operatorARate}
 0\le\dist_w(A^{**},\mathcal P_m^{\rm eq})-
 \dist_w(A^{**},\mathcal P_{\mathrm{ret}})\le\frac{4W}{3m}.
\end{equation}
\end{theorem}
\begin{proof}
Suppose $Q\in\mathcal P_{\mathrm{ret}}$ satisfies $\|A^{**}-Q\|_w\le2s$. For $i\in J_s$, $s/w_i<p_i\le1-p_i$. Thus $q_i(i)>0$ and $q_i(h(i))>0$. By Lemma~\ref{lem:idempotent}, both $i,h(i)$ belong to the same $F_\gamma$, so every $B\in\mathcal C_s$ with $\operatorname{card}(B)>1$ is contained in some $F_\gamma$. For $i\in J_s\cap B$, $\pi_\gamma(i)+\pi_\gamma(h(i))\ge1-s/w_i>1/2$. As above, $B=\{b,h(b),\ldots,h^{n-1}(b)\}$, where $n=\operatorname{card}(B)$. If $n\ge4$, then $b,h^2(b)\in J_s$ and
\[
1\ge\sum_{r=0}^3\pi_\gamma(h^r(b))>1,
\]
a contradiction. Hence $n\le3$.

We take $z=z^B$ as in the preceding construction for $Q|_{c_0}$. For $i,h(i)\in B$ with $h(i)\ne i$, \eqref{eq:operatorAOverlap} is equivalent to
\[
z_i\ge1-p_i-s/w_i,\quad z_{h(i)}\ge p_i-s/w_i,\quad z_i+z_{h(i)}\ge1-s/w_i.
\]
For $h(i)=i$ or $h(i)\notin B$, the condition is $z_i\ge1-s/w_i$. Since $\operatorname{card}(B)\le3$, \eqref{eq:operatorAIntervals} gives $l_j\le z_j^B\le u_j$ for $j\in B$. Thus \eqref{eq:operatorAFeasible} holds.

Suppose \eqref{eq:operatorAFeasible} holds. For $B\in\mathcal C_s$, we take $l=\sum_{j\in B}l_j\delta_j$ and $u=\sum_{j\in B}u_j\delta_j$. There exists $t\in[0,1]$ such that $z^B=(1-t)l+tu$ satisfies $\|z^B\|_{\ell^1}=1$. Then $l_j\le z_j^B\le u_j$ for $j\in B$. For $P$ as in the construction preceding \eqref{eq:operatorARounding}, with $L=3$, $P^{**}\in\mathcal P_{\mathrm{ret}}$. By \eqref{eq:operatorAIntervals}, $\|A^{**}-P^{**}\|_w\le2s$.

For $Q\in\mathcal P_m^{\rm eq}$ with $\|A^{**}-Q\|_w\le2s$, the preceding construction gives $mz_j^B\in\mathbb N_0$, $l_j\le z_j^B\le u_j$ and $\sum_{j\in B}mz_j^B=m$. Hence \eqref{eq:operatorAInteger} holds. Conversely, \eqref{eq:operatorAInteger} gives $n_j^B\in\mathbb N_0$ with $\lceil ml_j\rceil\le n_j^B\le\lfloor mu_j\rfloor$ for $j\in B$ and $\sum_{j\in B}n_j^B=m$. For $z^B=m^{-1}\sum_{j\in B}n_j^B\delta_j$, the same construction gives $Q\in\mathcal P_m^{\rm eq}$ with $\|A^{**}-Q\|_w\le2s$.

By Theorem~\ref{thm:operatorAGeneralMinimum}, there exists $P^{**}\in\mathcal P_{\mathrm{ret}}$ with $\|A^{**}-P^{**}\|_w=\dist_w(A^{**},\mathcal P_{\mathrm{ret}})$. By the preceding construction, it suffices to take $\operatorname{card}(\supp z^B)\le3$. From \eqref{eq:operatorARounding} and the triangle inequality, we obtain \eqref{eq:operatorARate}. The existence of a minimum for $\mathcal P_m^{\rm eq}$ also follows from Theorem~\ref{thm:operatorAGeneralMinimum}.
\end{proof}

\begin{corollary}\label{cor:operatorAArbitrary}
Under the hypotheses of Theorem~\ref{thm:weightedDistanceForA}, let $m\in\N$ and $s\ge0$. There exists $Q\in\mathcal P_{\mathrm{ret},m}$ with $\|A^{**}-Q\|_w\le2s$ if and only if $\operatorname{card}(B)\le3$ for every $B\in\mathcal C_s$ and there exists $\lambda\in\Delta_m$ such that, for each $B\in\mathcal C_s$, a partition $(J_{B,j})_{j\in B}$ of $\{1,\ldots,m\}$ satisfies
\begin{equation}\label{eq:operatorACommon}
 l_j\le\sum_{v\in J_{B,j}}\lambda_v\le u_j\qquad(j\in B).
\end{equation}
The distance to $\mathcal P_{\mathrm{ret},m}$ is twice the minimum of such $s$.
\end{corollary}
\begin{proof}
For $Q=\sum_{v=1}^m\lambda_v C_{g_v}^{**}\in\mathcal P_{\mathrm{ret},m}$ with $\|A^{**}-Q\|_w\le2s$, Theorem~\ref{thm:weightedDistanceForA} gives $\operatorname{card}(B)\le3$ for every $B\in\mathcal C_s$. The construction preceding that theorem preserves the coefficients and gives $z_j^B=\sum_{v\in J_{B,j}}\lambda_v$ with $l_j\le z_j^B\le u_j$. Conversely, for a partition satisfying \eqref{eq:operatorACommon}, we take the proper retractions $g_v(i)=j$ for $i\in B$ and $v\in J_{B,j}$, as in the same construction. By \eqref{eq:operatorAIntervals}, $\|A^{**}-\sum_v\lambda_v C_{g_v}^{**}\|_w\le2s$. The existence of a minimum follows from Theorem~\ref{thm:operatorAGeneralMinimum}.
\end{proof}

In the following example, $A^{**}\in\co(\Rret)$, but the distance to $\mathcal P_{\mathrm{ret}}$ is not given by any element of $\bigcup_{m\ge1}\mathcal P_{\mathrm{ret},m}$.
For $a_n=2n-1$ and $b_n=2n$, let $h(a_n)=b_n$, $h(b_n)=a_n$ and let $t_n\in[1/6,1/5]$ be distinct. Let $A=\tfrac34 I_{c_0}+\tfrac14 C_h$, $w_{a_n}=1/t_n$ and $w_{b_n}=1/(1/2-t_n)$. The proper retractions $g_1,g_2$ are constant on $B_n=\{a_n,b_n\}$ with values $a_n,b_n$, respectively. Then $A^{**}=\tfrac12 I_{\ell^\infty}+\tfrac14 C_{g_1}^{**}+\tfrac14 C_{g_2}^{**}$. For $z^{B_n}=(3/4-t_n)\delta_{a_n}+(1/4+t_n)\delta_{b_n}$, let $P$ be the projection given by the construction preceding \eqref{eq:operatorARounding}. Thus $P^{**}\in\mathcal P_{\mathrm{ret}}$ and $w_i\|(A^{**})_i-z^{B_n}\|_{\ell^1}=2$ for $i\in B_n$.

For $Q\in\mathcal P_{\mathrm{ret}}$ with $\|A^{**}-Q\|_w=2s\le2$, $q_{a_n}(a_n)\ge3/4-st_n>0$ and $q_{a_n}(b_n)\ge1/4-st_n>0$. By Lemma~\ref{lem:idempotent}, $q_{a_n}=q_{b_n}$. Since $q_{b_n}(b_n)\ge3/4-s(1/2-t_n)$, $1\ge q_{a_n}(a_n)+q_{a_n}(b_n)\ge3/2-s/2$. Hence $s\ge1$. For $s=1$, equality gives $Q=P^{**}$. If $P^{**}=\sum_{v=1}^m\lambda_v C_{g_v}^{**}$, then
\[
 \{1/4+t_n:n\ge1\}\subseteq\left\{\sum_{v\in J}\lambda_v:J\subseteq\{1,\ldots,m\}\right\},
\]
which is impossible. By Corollary~\ref{cor:operatorAArbitrary}, $\dist_w(A^{**},\mathcal P_{\mathrm{ret},m})>2$ for every $m\ge1$.

Suppose now that $0\le p_i\le1$.

\begin{theorem}\label{thm:operatorAGeneralMinimum}
Let $h:\N\to\N$ be bijective, $0\le p_i\le1$ for every $i$, and $A,w$ as above. For every $m\ge1$ and $\mathcal D\in\{\mathcal P_{\mathrm{ret},m},\mathcal P_m^{\rm eq}\}$, there exists $Q\in\mathcal D$ such that $\|A^{**}-Q\|_w=\dist_w(A^{**},\mathcal D)$.
If $\rho=\sup_i p_i<1$, there exists $Q_0\in\mathcal P_{\mathrm{ret}}$ such that $\|A^{**}-Q_0\|_w=\dist_w(A^{**},\mathcal P_{\mathrm{ret}})$. For $K=\lceil2/(1-\rho)\rceil$ and $m\ge1$,
\begin{equation}\label{eq:operatorAGeneralRate}
0\le\dist_w(A^{**},\mathcal P_m^{\rm eq})-\dist_w(A^{**},\mathcal P_{\mathrm{ret}})\le\frac{KW}{2m}.
\end{equation}
\end{theorem}
\begin{proof}
For $Q\in\mathcal P_{\mathrm{ret}}$ with $\|A^{**}-Q\|_w\le2s$, we take $D_B,\pi,z^B$ as in the construction preceding Theorem~\ref{thm:weightedDistanceForA}. Let $\rho=\sup_i p_i$. Suppose that either $\rho<1$ or $Q\in\mathcal P_{\mathrm{ret},m}$ for some $m\ge1$. For $B\in\mathcal C_s$ with $\operatorname{card}(B)>1$, let $k=\operatorname{card}(D_B)$ and $U_B=\{i\in J_s\cap D_B:h(i)\in D_B\}$. Since $B=\{h^r(b):0\le r<n\}$ and $D_B$ contains $B\setminus\{b\}$, $\operatorname{card}(U_B)\ge k-1$. For $i\in U_B$, $\pi(i)+\pi(h(i))\ge1-s/w_i>1-p_i\ge1-\rho$. If $\rho<1$ and $k\ge2$, injectivity of $h$ gives
\[
 (k-1)(1-\rho)<\sum_{i\in U_B}(\pi(i)+\pi(h(i)))\le2.
\]
Hence $k\le K$. If $Q\in\mathcal P_{\mathrm{ret},m}$, then $k\le\operatorname{card}(\supp\pi)\le m$.

In the first case let $L=K$; in the finite convex combination case let $L=m$. In each case $\operatorname{card}(\supp z^B)\le L$ and $\operatorname{card}(B)\le L+1$. Let $H_i=\{h^v(i):v\in\mathbb Z,\ -L\le v\le L\}$. Then $B\subseteq H_i$ for $i\in B$, $\{i:j\in H_i\}=H_j$ and $\operatorname{card}(H_j)\le2L+1$. The projection $P$ given by $(Px)_i=\langle z^B,x\rangle$ for $i\in B$ satisfies $\|A^{**}-P^{**}\|_w\le2s$ and $P^{**}\in\mathcal P_{\mathrm{ret}}$ by \eqref{eq:operatorARounding}. If $Q$ is a finite convex combination, the construction preserves its coefficients, with $g_v(i)\in H_i$ for the proper retractions of $P^{**}$.

For $\rho<1$, we choose $Q_n\in\mathcal P_{\mathrm{ret}}$ with $\|A^{**}-Q_n\|_w\to\dist_w(A^{**},\mathcal P_{\mathrm{ret}})$. By the preceding construction with $L=K$, the sequence may be chosen so that $\supp q_i^{(n)}\subseteq H_i$, $\operatorname{card}(\supp q_i^{(n)})\le K$ and $q_i^{(n)}(j)>0\implies q_i^{(n)}=q_j^{(n)}$. Since $\N$ is countable and each $H_i$ is finite, there exists a subsequence with $\|q_i^{(n)}-q_i\|_{\ell^1}\to0$ for every $i\in\N$. Then $q_i\in\ell^1_+$, $\|q_i\|_{\ell^1}=1$, $\supp q_i\subseteq H_i$ and $\operatorname{card}(\supp q_i)\le K$. Since $\{i:j\in H_i\}=H_j$ is finite, $(P_0x)_i=\langle q_i,x\rangle$ defines a pre-Markov operator on $c_0$. If $q_i(j)>0$, then $q_i^{(n)}(j)>0$ for all sufficiently large $n$, so $q_i=q_j$. Thus $\sum_j q_i(j)q_j=q_i$ and $P_0^2=P_0$.

For each distinct vector $q$ among the $q_i$, let $E_q=\{i:q_i=q\}$. For $j\in\supp q$, $E_q\subseteq H_j$ and $j\in E_q$. Thus the sets $E_q$ form a partition into finite sets and $\supp q\subseteq E_q$. By \eqref{eq:operatorARounding}, for every $r\ge1$ there exists $S_r\in\mathcal P_r^{\rm eq}$ with $\|P_0^{**}-S_r\|\le K/(2r)$. Hence $P_0^{**}\in\mathcal P_{\mathrm{ret}}$ and
\[
 \dist_w(A^{**},\mathcal P_{\mathrm{ret}})\le\|A^{**}-P_0^{**}\|_w\le\liminf_n\|A^{**}-Q_n\|_w=\dist_w(A^{**},\mathcal P_{\mathrm{ret}}).
\]
For $r=m$, \eqref{eq:operatorAGeneralRate} follows from the triangle inequality.

Let $\mathcal D\in\{\mathcal P_{\mathrm{ret},m},\mathcal P_m^{\rm eq}\}$. As above, with $L=m$, we take a sequence $Q_n=\sum_{v=1}^m\lambda_v^{(n)}C_{g_v^{(n)}}^{**}\in\mathcal D$ with $\|A^{**}-Q_n\|_w\to\dist_w(A^{**},\mathcal D)$, $g_v^{(n)}(i)\in H_i$ and $q_i^{(n)}(j)>0\implies q_i^{(n)}=q_j^{(n)}$. Since $\Delta_m$ is compact and $H_i$ is finite for every $i$, a subsequence satisfies $\lambda^{(n)}\to\lambda\in\Delta_m$ and $g_v^{(n)}(i)=g_v(i)$ for all sufficiently large $n$ (for each $i,v$). For $j=g_v(i)$, eventually $g_v^{(n)}(i)=j$ and $g_v^{(n)}(j)=g_v(j)$, so $g_v(j)=j$. Also $g_v^{-1}(\{j\})\subseteq H_j$. Thus $g_v$ is a proper retraction.

For $Q=\sum_{v=1}^m\lambda_v C_{g_v}^{**}$, $\|q_i^{(n)}-q_i\|_{\ell^1}\to0$ for every $i$. As for $P_0$, $q_i(j)>0\implies q_i=q_j$ and $Q^2=Q$. If $\mathcal D=\mathcal P_m^{\rm eq}$, then $\lambda_v=1/m$ for $1\le v\le m$. Hence $Q\in\mathcal D$ and $\dist_w(A^{**},\mathcal D)\le\|A^{**}-Q\|_w\le\liminf_n\|A^{**}-Q_n\|_w=\dist_w(A^{**},\mathcal D)$.
\end{proof}

The condition $\rho<1$ cannot be replaced by $p_i<1$ for every $i$. For a bijection $h:\N\to\N$ with $\{h^v(1):v\in\mathbb Z\}=\N$, let $a_i=2^{-i-4}$, $p_i=1-a_i$ and $w_i=1/(1-2a_i)$. Then $0<p_i<1$, $\sup_i p_i=1$ and $1\le w_i\le16/15$. Thus
\begin{equation}\label{eq:operatorANonminimum}
 \dist_w(A^{**},\mathcal P_{\mathrm{ret}})=2<\|A^{**}-Q\|_w\qquad(Q\in\mathcal P_{\mathrm{ret}}).
\end{equation}
If $\|A^{**}-Q\|_w\le2$, then $q_i(h(i))\ge p_i-1/w_i=a_i>0$ for every $i$. Since $h$ is surjective, Lemma~\ref{lem:idempotent} gives $\N=F_\gamma$ for some $\gamma\in\Gamma$, contrary to $\operatorname{card}(F_\gamma)<\infty$.

For $s>1$, $J_s$ is finite since $w_ip_i\to1$. Thus $\mathcal C_s$ consists of finite sets with uniformly bounded cardinality. For $b_B\in B\in\mathcal C_s$, let $u^B=\sum_{i\in B\cap J_s}2a_i\delta_{h(i)}+\sum_{i\in B\setminus J_s}2a_i\delta_i$ and $z^B=u^B+(1-\|u^B\|_{\ell^1})\delta_{b_B}$. Since $\|u^B\|_{\ell^1}\le1/8$, $z^B\in\ell^1_+$, $\|z^B\|_{\ell^1}=1$ and $\supp z^B\subseteq B$. For $i\in J_s$, $\min\{p_i,z^B_{h(i)}\}\ge2a_i\ge1-s/w_i$. For $i\notin J_s$, $\min\{1-p_i,z_i^B\}\ge a_i\ge1-s/w_i$. By \eqref{eq:operatorARounding}, the corresponding projection $P$ satisfies $P^{**}\in\mathcal P_{\mathrm{ret}}$ and $\|A^{**}-P^{**}\|_w\le2s$. Letting $s\downarrow1$ gives \eqref{eq:operatorANonminimum}.

For $s\ge0$, let $J_s,\mathcal C_s$ be as above and let $a_i(s)=\max\{0,1-s/w_i\}$. For finite $B\in\mathcal C_s$ with $\operatorname{card}(B)>1$, let $Z_B(s)$ consist of $z\in\ell^1_+$ with $\supp z\subseteq B$, $\|z\|_{\ell^1}=1$ and
\begin{equation}\label{eq:generalLocal}
 z_i\ge1-p_i-s/w_i,\quad z_{h(i)}\ge p_i-s/w_i,\quad z_i+z_{h(i)}\ge1-s/w_i\quad(i\in B).
\end{equation}
For $B=\{i\}$, $Z_B(s)=\{\delta_i\}$. Let
\begin{equation}\label{eq:generalThreshold}
 s_* = \inf\{s\ge0:\operatorname{card}(B)<\infty,\ Z_B(s)\ne\varnothing\ (B\in\mathcal C_s)\}.
\end{equation}
Since $\mathcal C_W$ consists of singletons, $s_*\le W$. If every $B\in\mathcal C_{s_*}$ is finite, let
\begin{equation}\label{eq:generalTail}
 \theta_k=\sup_{B\in\mathcal C_{s_*}}\min_{\substack{E\subseteq B\\\operatorname{card}(E)\le k}}\sum_{i\in B\setminus E}a_i(s_*)\qquad(k\ge1).
\end{equation}

\begin{theorem}\label{thm:generalWeightedDistance}
Let $h:\N\to\N$ be bijective, $0\le p_i\le1$ for every $i$, and $A,w$ as above. Then
\begin{equation}\label{eq:generalDistance}
 \dist_w(A^{**},\mathcal P_{\mathrm{ret}})=2s_*.
\end{equation}
For every $m\ge1$,
\begin{equation}\label{eq:generalRateAll}
 0\le\dist_w(A^{**},\mathcal P_m^{\rm eq})-2s_*\le\frac{2W}{m}.
\end{equation}
There exists $Q\in\mathcal P_{\mathrm{ret}}$ such that $\|A^{**}-Q\|_w=2s_*$ if and only if
\begin{equation}\label{eq:generalExist}
 \operatorname{card}(B)<\infty,\ Z_B(s_*)\ne\varnothing\ (B\in\mathcal C_{s_*}),\qquad\lim_{k\to\infty}\theta_k=0.
\end{equation}
\end{theorem}
\begin{proof}
By the construction preceding Theorem~\ref{thm:weightedDistanceForA}, the conditions in \eqref{eq:generalThreshold} are necessary for a pre-Markov projection $P:c_0\to c_0$ with $\|A^{**}-P^{**}\|_w\le2s$. For $B\in\mathcal C_s$ with $\operatorname{card}(B)>1$, $h(i)\ne i$ for $i\in B$. As in the proof of Theorem~\ref{thm:weightedDistanceForA}, \eqref{eq:operatorAOverlap} is equivalent to \eqref{eq:generalLocal}. Conversely, for $z^B\in Z_B(s)$, the operator given by $(Px)_i=\langle z^B,x\rangle$ for $i\in B$ is such a projection. For $B=\{i\}$, $h(i)=i$ or $w_ip_i\le s$.

For $s$ satisfying the conditions in \eqref{eq:generalThreshold}, we choose $z^B\in Z_B(s)$ for each $B\in\mathcal C_s$. Each nonsingleton $B$ is of the form $\{b,h(b),\ldots,h^{n-1}(b)\}$ with $n=\operatorname{card}(B)$, $h^n(b)=b$ or $h^n(b)\notin B$. Let $\xi_j=z^B_{h^{j-1}(b)}$ for $1\le j\le n$, $S_0=0$ and $S_j=\sum_{v=1}^j\xi_v$. For $m\ge1$, let $\xi'_j=(\lfloor mS_j\rfloor-\lfloor mS_{j-1}\rfloor)/m$ and $\widetilde z^B=\sum_{j=1}^n\xi'_j\delta_{h^{j-1}(b)}$. For $\varepsilon_j=mS_j-\lfloor mS_j\rfloor$, $0\le\varepsilon_j<1$, $\varepsilon_0=\varepsilon_n=0$, $\xi'_j\ge0$ and $\sum_j\xi'_j=1$. Then
\[
 m(\xi'_j-\xi_j)=\varepsilon_{j-1}-\varepsilon_j,\qquad m(\xi'_j+\xi'_{j+1}-\xi_j-\xi_{j+1})=\varepsilon_{j-1}-\varepsilon_{j+1}\quad(j<n).
\]
The first equality also holds for $j=n$, and $m(\xi'_n+\xi'_1-\xi_n-\xi_1)=\varepsilon_{n-1}-\varepsilon_1$. Thus each of $|\widetilde z^B_i-z_i^B|$, $|\widetilde z^B_{h(i)}-z^B_{h(i)}|$ and $|\widetilde z^B_i+\widetilde z^B_{h(i)}-z^B_i-z^B_{h(i)}|$ is less than $1/m$ for $i\in B$. Since $W/(mw_i)\ge1/m$, the inequalities in \eqref{eq:generalLocal} hold for $\widetilde z^B$ on $B\in\mathcal C_s$ with $s+W/m$ in place of $s$.

For $B=\{i\}$, $\widetilde z^B=\delta_i$. For each $B$, the numbers $m\widetilde z_j^B$ are nonnegative integers with sum $m$. As in the construction preceding \eqref{eq:operatorARounding}, with $L=m$, the vectors $\widetilde z^B$ give $Q_m\in\mathcal P_m^{\rm eq}$. Then $\|A^{**}-Q_m\|_w\le2s+2W/m$. The preceding necessary conditions and the infimum over $s$ give
\[
 2s_*\le\dist_w(A^{**},\mathcal P_{\mathrm{ret}})\le\dist_w(A^{**},\mathcal P_m^{\rm eq})\le2s_*+2W/m.
\]
Letting $m\to\infty$ gives \eqref{eq:generalDistance}, and \eqref{eq:generalRateAll} follows.

Suppose $Q\in\mathcal P_{\mathrm{ret}}$ and $\|A^{**}-Q\|_w=2s_*$. We take $D_B,j_B,\pi,z^B$ as in the construction preceding Theorem~\ref{thm:weightedDistanceForA}, with $s=s_*$. For $\varepsilon>0$, there exists $T\in\co(\Rret)$ with $\|Q-T\|<\varepsilon$, where $T$ is a convex combination of $M$ elements of $\Rret$. For a nonsingleton $B$, let $i_0\in D_B$ and $E_B=(B\cap\supp T_{i_0})\cup\{j_B\}$. Then $\operatorname{card}(E_B)\le M+1$ and $\sum_{j\in B\setminus E_B}z_j^B\le\|\pi-T_{i_0}\|_{\ell^1}<\varepsilon$. By \eqref{eq:generalLocal}, $a_i(s_*)\le z_i^B+z_{h(i)}^B$ for $i\in B$. For $G_B=B\cap(E_B\cup h^{-1}(E_B))$, $\operatorname{card}(G_B)\le2(M+1)$ and
\[
 \sum_{i\in B\setminus G_B}a_i(s_*)\le\sum_{i\in B\setminus G_B}(z_i^B+z_{h(i)}^B)\le2\sum_{j\in B\setminus E_B}z_j^B<2\varepsilon.
\]
For $B=\{i\}$, $G_B=B$. Hence $\theta_{2(M+1)}\le2\varepsilon$. Since $\theta_k$ decreases and $\varepsilon>0$ is arbitrary, $\theta_k\to0$.

Conversely, suppose \eqref{eq:generalExist} holds. For a nonsingleton $B$, we take $z^B\in Z_B(s_*)$, $b_B\in B$ and write $d_j=\max\{a_i(s_*):i\in B,\ j\in\{i,h(i)\}\}$ for $j\in B$. Let $v^B=\sum_{j\in B}\min\{z_j^B,d_j\}\delta_j$ and $u^B=v^B+(1-\|v^B\|_{\ell^1})\delta_{b_B}$. Then $u^B\in\ell^1_+$, $\|u^B\|_{\ell^1}=1$ and $\supp u^B\subseteq B$. For $a_i=a_i(s_*)$ and $t_i=s_*/w_i$, $d_i\ge a_i\ge1-p_i-t_i$, so $u_i^B\ge1-p_i-t_i$. If $h(i)\in B$, then $d_{h(i)}\ge a_i\ge p_i-t_i$ and $u_{h(i)}^B\ge p_i-t_i$. Also
\[
 u_i^B+u_{h(i)}^B\ge\min\{z_i^B,a_i\}+\min\{z_{h(i)}^B,a_i\}\ge\min\{z_i^B+z_{h(i)}^B,a_i\}=a_i.
\]
If $h(i)\notin B$, then $p_i\le t_i$, $z_i^B\ge a_i$ and $u_i^B\ge a_i$, while $u_{h(i)}^B=0$. Thus $u^B\in Z_B(s_*)$.

For $E\subseteq B$, let $E_B=B\cap(E\cup h(E)\cup\{b_B\})$. For $j\in B\setminus E_B$, $u_j^B\le d_j\le\sum_{i\in B\setminus E,\ j\in\{i,h(i)\}}a_i(s_*)$. Hence $\sum_{j\in B\setminus E_B}u_j^B\le2\sum_{i\in B\setminus E}a_i(s_*)$. For $\varepsilon>0$, there exists $k$ with $2\theta_k<\varepsilon$. There exists $E\subseteq B$ with $\operatorname{card}(E)\le k$ and $\sum_{i\in B\setminus E}a_i(s_*)\le\theta_k$. Then $1\le\operatorname{card}(E_B)\le2k+1$ and $\sum_{j\in B\setminus E_B}u_j^B<\varepsilon$. For $B=\{i\}$, $u^B=\delta_i$ and $E_B=B$. The operator $P$ given by $(Px)_i=\langle u^B,x\rangle$ for $i\in B$ is a pre-Markov projection with $\|A^{**}-P^{**}\|_w\le2s_*$. As in the proof of Theorem~\ref{thm:weightedMinimumExistence}, we obtain $\widehat u^B$ by restricting $u^B$ to $E_B$ and assigning the remaining mass to one $j_B\in E_B$. Thus $\operatorname{card}(\supp\widehat u^B)\le2k+1$ and $\sup_B\|u^B-\widehat u^B\|_{\ell^1}\le2\varepsilon$. By \eqref{eq:operatorARounding}, there exists $Q_r\in\mathcal P_r^{\rm eq}$ with $\|P^{**}-Q_r\|\le2\varepsilon+(2k+1)/(2r)$. Hence $P^{**}\in\mathcal P_{\mathrm{ret}}$. Equation \eqref{eq:generalDistance} gives $\|A^{**}-P^{**}\|_w=2s_*$.
\end{proof}

In the following examples, each $B\in\mathcal C_{s_*}$ is finite and $Z_B(s_*)\ne\varnothing$, but $\theta_k$ need not converge to zero.
For a strictly increasing sequence $(n_k)$ of integers with $n_1\ge3$, let $(B_k)$ be a partition of $\N$ into consecutive finite sets $B_k=\{i_{k,1},\ldots,i_{k,n_k}\}$, $i_{k,1}<\cdots<i_{k,n_k}$. Let $h(i_{k,j})=i_{k,j+1}$ for $j<n_k$ and $h(i_{k,n_k})=i_{k,1}$. For $0<b_k\le1/n_k$ with $b_1=1/n_1$, $p_i=1-b_k$ and $w_i=1/(1-2b_k)$ for $i\in B_k$. Then $0<p_i<1$, $\sup_i p_i=1$ and $W=n_1/(n_1-2)$. Hence
\begin{equation}\label{eq:example72distance}
 \dist_w(A^{**},\mathcal P_{\mathrm{ret}})=2<\dist_w(A^{**},\mathcal P_{\mathrm{ret},m})\qquad(m\ge1).
\end{equation}
There exists $Q\in\mathcal P_{\mathrm{ret}}$ with $\|A^{**}-Q\|_w=2$ if and only if $n_k b_k\to0$.

Since $w_ip_i=(1-b_k)/(1-2b_k)>1$, $\mathcal C_s=\{B_k:k\ge1\}$ for $s\le1$. For $s\le1$ and $z\in Z_{B_1}(s)$, \eqref{eq:generalLocal} gives $1\ge\sum_{i\in B_1}z_{h(i)}\ge n_1(1-b_1-s(1-2b_1))$, so $s\ge1$. At $s=1$, \eqref{eq:generalLocal} reduces to $z_j\ge b_k$ for $j\in B_k$, which is possible since $n_kb_k\le1$. Hence $s_*=1$. By \eqref{eq:generalTail}, $\theta_r=2\sup_{k\ge1}b_k\max\{n_k-r,0\}$. If $n_kb_k\to0$, then $\theta_r\to0$. Conversely, for fixed $r$, $\theta_r\ge2\limsup_k n_kb_k$ since $b_k\to0$. The existence condition follows from Theorem~\ref{thm:generalWeightedDistance}.

For $n_k>m$, every $Q\in\mathcal P_{\mathrm{ret},m}$ satisfies
\begin{equation}\label{eq:example72lower}
 \|A^{**}-Q\|_w\ge\frac{2(1-b_k)}{1-2b_k}.
\end{equation}
Otherwise $q_i(h(i))>0$ for every $i\in B_k$. As in the proof of Theorem~\ref{thm:ordinaryDistance}, $B_k\subseteq F_\gamma$ for some $\gamma$, so $\operatorname{card}(\supp q_i)\ge n_k>m$ for $i\in B_k$. This gives \eqref{eq:example72distance}.

For $b_k=1/n_k$ for every $k$, $\theta_r=2$ for every $r$ and the weighted distance to $\mathcal P_{\mathrm{ret}}$ is not given by any element of that set. There is a unique pre-Markov projection $P:c_0\to c_0$ with $\|A^{**}-P^{**}\|_w=2$, given by $(Px)_i=n_k^{-1}\sum_{j\in B_k}x_j$ for $i\in B_k$. To see uniqueness, for any such projection, Lemma~\ref{lem:idempotent} gives $q_i=\pi_{\gamma(k)}$ on $B_k$ with $\pi_{\gamma(k)}(j)\ge1/n_k$ for $j\in B_k$. Thus $\pi_{\gamma(k)}=n_k^{-1}\sum_{j\in B_k}\delta_j$. As in the proof of Theorem~\ref{thm:nonminimum-example}(ii), $\dist(P^{**},\Fret)=2$.

For $b_1=1/n_1$ and $b_k=1/n_k^2$ for $k\ge2$, $n_kb_k\to0$. For $t_k\in B_k$, let $z^{B_k}=b_k\sum_{j\in B_k}\delta_j+(1-n_kb_k)\delta_{t_k}$ and $P$ given by $(Px)_i=\langle z^{B_k},x\rangle$ for $i\in B_k$. Then $\|A^{**}-P^{**}\|_w=2$ and $\|z^{B_k}-\delta_{t_k}\|_{\ell^1}=2(n_k-1)b_k\to0$. For $N\ge1$, let $P_N$ satisfy $(P_Nx)_i=\langle z^{B_k},x\rangle$ for $i\in B_k$, $k\le N$, and $(P_Nx)_i=x_{t_k}$ for $i\in B_k$, $k>N$. By \eqref{eq:operatorARounding}, $P_N^{**}\in\mathcal P_{\mathrm{ret}}$ and $\|P^{**}-P_N^{**}\|=\sup_{k>N}2(n_k-1)b_k\to0$. Hence $P^{**}\in\mathcal P_{\mathrm{ret}}$, while \eqref{eq:example72lower} gives $\|A^{**}-Q\|_w>2$ for $Q\in\bigcup_{m\ge1}\mathcal P_{\mathrm{ret},m}$.

For $0<C<2$, the first example can be used with $n_1\ge3$ such that $2(n_1-2)/n_1>C$, $n_{k+1}=1+\prod_{j=1}^kn_j$ and $m_k=n_k-1$ for $k\ge2$. Then $n_j\mid m_k$ for $j<k$ and
\begin{equation}\label{eq:example72exact}
 \dist_w(A^{**},\mathcal P_{m_k}^{\rm eq})=\dist_w(A^{**},\mathcal P_{\mathrm{ret},m_k})=2+\frac2{m_k-1}\quad(k\ge2).
\end{equation}
The lower bound follows from \eqref{eq:example72lower} on $B_k$. For the upper bound, the projection $P_k$ is given by $(P_kx)_i=n_j^{-1}\sum_{t\in B_j}x_t$ for $i\in B_j$, $j<k$, and $(P_kx)_i=x_i$ otherwise. Since $n_j\mid m_k$ for $j<k$, the construction preceding \eqref{eq:operatorARounding} gives $P_k^{**}\in\mathcal P_{m_k}^{\rm eq}$. For $i\in B_j$, $w_i\|(A^{**})_i-(P_k^{**})_i\|_{\ell^1}=2$ if $j<k$, and equals $2+2/(n_j-2)\le2+2/(n_k-2)$ otherwise. This gives \eqref{eq:example72exact}. Since $W=n_1/(n_1-2)$,
\[
 \lim_{k\to\infty}\frac{m_k}{W}(\dist_w(A^{**},\mathcal P_{m_k}^{\rm eq})-2)=\frac2W>C.
\]
By \eqref{eq:example72exact}, the same limit holds for $\mathcal P_{\mathrm{ret},m_k}$. Thus, for every $0<C<2$, there exist fixed $A$ and $w$ such that $\dist_w(A^{**},\mathcal P_m^{\rm eq})-\dist_w(A^{**},\mathcal P_{\mathrm{ret}})>CW/m$ for infinitely many $m$. The constant $2$ in \eqref{eq:generalRateAll} cannot be decreased. By \eqref{eq:example72exact}, $\dist_w(A^{**},\mathcal P_{m_k}^{\rm eq})>(1+1/m_k)\dist_w(A^{**},\mathcal P_{\mathrm{ret}})$. Hence Theorem~\ref{thm:rateBound} does not extend to these operators $A^{**}$.

\section*{Statements and Declarations}
\noindent\textbf{Funding.} The authors did not receive financial support for this work.

\noindent\textbf{Competing interests.} The authors declare that they have no competing interests.

\noindent\textbf{Data availability.} Data sharing is not applicable to this article because the study is purely theoretical.

\noindent\textbf{Declaration of generative AI and AI-assisted technologies in the writing process.} During the preparation of this work the authors used Claude (Anthropic) to draft a revised version of the introduction, to check proofs and to suggest improvements in the presentation. After using this tool, the authors reviewed and edited the content as needed and take full responsibility for the content of the publication.

\end{document}